\documentclass[12pt]{amsart}

\usepackage{amsthm}
\usepackage{amssymb}
\usepackage{amsmath}
\usepackage{empheq}
\usepackage[shortlabels]{enumitem}
\usepackage{geometry}
\usepackage{url}

\newtheorem{theorem}{Theorem}[section]
\newtheorem{lemma}[theorem]{Lemma}
\newtheorem{proposition}[theorem]{Proposition}
\newtheorem{corollary}[theorem]{Corollary}
\theoremstyle{definition}
\newtheorem{definition}[theorem]{Definition}

\newtheorem{example}[theorem]{Example}
\theoremstyle{remark}
\newtheorem{remark}[theorem]{Remark}
\newcommand{\NN}{\mathbb{N}}
\newcommand{\RR}{\mathbb{R}}
\newcommand{\PP}{\mathbb{P}}
\newcommand{\EE}{\mathbb{E}}
\def\BB{\mathbb{B}}
\newcommand{\1}{\mathbf{1}}
\newcommand{\norm}[1]{\lVert #1\rVert}

\newcommand{\floor}[1]{\left\lfloor #1\right\rfloor}
\newcommand{\seq}[1]{\{#1\}}
\newcommand{\fluc}[3]{J_{{#1},{#2}}\{{#3}\}}

\newcommand{\flucinf}[2]{J_{{#1}}\{{#2}\}}

\begin{document}
\title[Oscillations in the Strong Law of Large Numbers]{Oscillations in the Strong Law of Large Numbers for Dependent Processes on Banach Spaces}
\author{Morenikeji Neri}
\maketitle
\begin{center}
{\scriptsize
Department of Mathematics, Technische Universit\"at Darmstadt\\
E-mail: neri@mathematik.tu-darmstadt.de}
\end{center}
\begin{abstract}
For $1\le p<2$ and $r>p$, we study when the normalised partial sums
$n^{-1/p}\sum_{i=1}^n X_i$ of random variables in a separable Banach space $\mathbb{B}$
have finite $r$-variation almost surely. We show
that this holds for every centred, i.i.d.\ sequence in $L_p(\mathbb{B})$ and every $r>p$ if and only if
$\mathbb{B}$ is of stable type $p$, and we prove a corresponding weak-type $(p,p)$
inequality. Thus, we extend de Acosta's Theorem, which states that the Marcinkiewicz--Zygmund Strong Law
of Large Numbers itself characterises the weaker property of Rademacher type
$p$.  In the case $p=1$, our result yields a new characterisation
of the B-convex spaces.

We then turn to pairwise i.i.d.\ sequences. Answering a question of
Th\`anh, we show that for $1<p<2$ the Marcinkiewicz--Zygmund Strong Law of
Large Numbers can fail for pairwise i.i.d.\ sequences in $L_p(\mathbb{B})$ even when
$\mathbb{B}$ is of Rademacher type $2$. We therefore introduce the notion of pairwise
type for Banach spaces. Concretely, we say that $\mathbb{B}$ is of pairwise type $p$ if it satisfies the von Bahr--Esseen inequality for centred,
pairwise independent, $L_p(\mathbb{B})$ random variables, and that it is of
pairwise stable type $p$ if it is of pairwise type $q$ for some $q>p$. We study some properties of pairwise type, including showing that
pairwise stable type $p$ implies our variational strengthening of the
Marcinkiewicz--Zygmund Strong Law of Large Numbers for pairwise i.i.d.\
sequences.

When $\mathbb{B} = \mathbb{R}$, our results provide a variational strengthening of Rio's Marcinkiewicz--Zygmund Strong Law of Large
Numbers for pairwise i.i.d.\ random variables. In the i.i.d.\ case with $p=1$,
our results extend the weak-type $(1,1)$ estimate of Jones, Kaufman, Rosenblatt and
Wierdl, for ergodic averages, from $r>2$ to $1<r\le 2$.
\end{abstract}
\date{\today}


\section{Introduction}
The seminal work of Jones, Kaufman, Rosenblatt, and Wierdl \cite{jones:1998:oscillation} uses oscillatory seminorms to give qualitative and quantitative generalisations of the Pointwise Ergodic Theorems and the Martingale Convergence Theorems. Recall that, for a real sequence $\seq{x_n}$, an interval $I\subseteq\NN$, and $r\geq 1$, the variation seminorm is defined by
\[
 V^r(\seq{x_n};I)
 :=
 \sup_{n_1<\cdots<n_J,\ n_j\in I}
 \left(\sum_{j=1}^{J-1}|x_{n_j}-x_{n_{j+1}}|^r\right)^{1/r}.
\]
We write $V^r(\seq{x_n}):=V^r(\seq{x_n};\NN^*)$. If $V^r(\seq{x_n})$ is finite for some $r\geq 1$, then $\seq{x_n}$ converges, but the converse need not hold. Thus, finiteness of $V^r(\seq{x_n})$ says more than convergence alone, as it also restricts how much $\seq{x_n}$ can oscillate. A bound on $V^r(\seq{x_n})$ quantifies this restriction.

Suppose that $\seq{X_n}$ is a stationary sequence of integrable random variables. An immediate consequence of Theorem~B in \cite{jones:1998:oscillation} is that, for every $r>2$, we have, almost surely,
\begin{equation*}
 V^r\left(\left\{\frac{1}{n}\sum_{k=1}^{n}X_k\right\}\right)<\infty,
\end{equation*}
which strengthens the almost sure convergence asserted by the Strong Law of Large Numbers for stationary random variables or, equivalently, by the Pointwise Ergodic Theorem.\footnote{In \cite{jones:1998:oscillation}, the result is proved for the ergodic averages of an integrable function on a dynamical system. The formulation for stationary random variables follows by taking the shift on the path space of the sequence.} In fact, it follows from a weak-type $(1,1)$ inequality. Concretely, for every $a>0$, we have
\begin{equation}
\label{eq:weak(1,1)}
 \PP\left( V^r\left(\left\{\frac{1}{n}\sum_{k=1}^{n}X_k\right\}\right)\geq a\right)\lesssim_{r}\frac{\norm{X_1}_{L_1}}{a}.
\end{equation}
 Here and throughout this article, for real numbers $a,b$, we write $a\lesssim b$ if $a\leq Cb$ for some absolute constant $C>0$. For real numbers $x_1,\ldots,x_k$, we write $a\lesssim_{x_1,\ldots,x_k}b$ if $a\leq C(x_1,\ldots,x_k)b$ for some constant $C(x_1,\ldots,x_k)>0$ depending only on $x_1,\ldots,x_k$. In addition, for $a\le b$, we shall write $[a;b]:= \{a,a+1,\ldots, b\}$ with a similar convention for open and half-open intervals. 

 The use of $r$-variation in pointwise ergodic theory goes back to Bourgain \cite[Corollary~3.25]{bourgain1989arithmetic}, who proved an $L_2$ bound for the $r$-variation of the usual ergodic averages for every $r>2$. Such a bound not only implies almost everywhere convergence but also controls the number of $\varepsilon$-fluctuations of the averages for each $\varepsilon>0$; see, for instance, \cite{mirek2022oscillation} (see also Section \ref{subsec:learn}). Jones, Kaufman, Rosenblatt and Wierdl \cite[Theorem~B]{jones:1998:oscillation} extended Bourgain's estimate to $L_p$ for $1<p<\infty$ and obtained a weak type $(1,1)$ bound. There has also been recent interest in using the variation to study the almost sure convergence of averages along polynomial iterates, see \cite{mirek:stein:trojan:2017} and \cite{krause:mirek:tao:2022} for example and relevant work on studying the variation for sums of processes \cite{bretagnolle:1972:variation,dudley:1997:empirical,lewko:lewko:2015,qian:1998:variation}.

It is natural to ask to what extent the results of \cite{jones:1998:oscillation} extend to Strong Laws of Large Numbers for sequences of random variables that are not stationary. In this setting, we no longer have the correspondence with ergodic averages that allows one to apply the harmonic analysis techniques of \cite{jones:1998:oscillation} directly. These questions were posed by the author in \cite{neri:unpub:2026:oscillations,neri:2026:oscillations}, where we initiated the study of oscillations in the Strong Law of Large Numbers for dependent random variables. Beyond the usual Strong Law of Large Numbers for the sample means, it is also natural to ask what can be said about oscillations in the Marcinkiewicz--Zygmund Strong Law of Large Numbers.

Our first main result gives a quantitative bound on the oscillations in Rio's Marcinkiewicz--Zygmund Strong Law of Large Numbers for pairwise i.i.d.\ random variables \cite{rio:1995:vitesses}. In particular, we extend the weak type (1,1) bounds we presented in \eqref{eq:weak(1,1)} to this class of random variables.
\begin{theorem}\label{thm:main}
Let $1\leq p< 2$, $r>p$ and let $\seq{X_n}$ be pairwise i.i.d.\ $L_p$ random variables satisfying $\EE(X_1)=0$. Set $S_n:=\sum_{i=1}^{n}X_i$. Then, for every $t>0$,
\[
 \PP\left(V^r\left(\left\{\frac{S_n}{n^{1/p}}\right\}\right)\ge t\right)
 \lesssim_{p,r} \frac{\EE(|X_1|^p)}{t^p}.
\]
\end{theorem}
Theorem~\ref{thm:main} answers the almost sure finiteness and weak-type questions raised by the author in \cite[Problem~5.3]{neri:unpub:2026:oscillations} and quantifies the oscillations in the Marcinkiewicz--Zygmund Strong Law of Large Numbers for pairwise i.i.d.\ random variables. It also gives a qualitative strengthening of Rio's result.
\begin{corollary}
\label{cor:main:intro}
    Let $1\leq p< 2$, $r>p$, and let $\seq{X_n}$ be pairwise i.i.d.\ $L_p$ random variables satisfying $\EE(X_1)=0$. Set $S_n:=\sum_{i=1}^{n}X_i$. Then,
    \[
 V^r\left(\left\{\frac{S_n}{n^{1/p}}\right\}\right)<\infty
\]
almost surely.
\end{corollary}
In the i.i.d.\ case with $p=1$, Theorem~\ref{thm:main} extends the weak-type $(1,1)$ estimate of \cite{jones:1998:oscillation}, recalled in \eqref{eq:weak(1,1)}, to the range $1<r\leq 2$. The restriction $r > 2$ in \cite{jones:1998:oscillation} cannot be removed as the 2-variation of the ergodic averages is not bounded on any $L_p$ space, even for bounded functions (see \cite[Section 12]{krause:mirek:tao:2022} for example). To our knowledge, this qualitative result, Corollary \ref{cor:main:intro}, is new even for the Marcinkiewicz--Zygmund Strong Law of Large Numbers, even for i.i.d. sequences, except when $p = 1$ and $r > 2$, where it follows from \eqref{eq:weak(1,1)}.

The condition $r>p$, in Theorem \ref{thm:main}, is optimal, even for bounded i.i.d.\ random variables.

\begin{example}\label{ex:variation-optimal}
Let $\seq{X_{n}}$ be i.i.d.\ with
$\PP(X_{n}=1)=\PP(X_{n}=-1)=\frac{1}{2}$, and set
$S_{n}:=\sum_{i=1}^{n}X_{i}$. We show that, for $1\leq r\leq p<2$,
\[
 V^{r}\left(\left\{\frac{S_{n}}{n^{1/p}}\right\}\right)=\infty
\]
almost surely. Since $p\geq 1$, we have
$0\leq (1+\frac{1}{n})^{1/p}-1\leq\frac{1}{n}$. Thus,
\begin{align*}
 (n+1)^{1/p}
 \left|\frac{S_{n+1}}{(n+1)^{1/p}}-\frac{S_{n}}{n^{1/p}}\right|
 &=\left|X_{n+1}
   -\left(\left(1+\frac{1}{n}\right)^{1/p}-1\right)S_{n}\right|\\
 &\geq 1-\frac{|S_{n}|}{n}.
\end{align*}
By the Strong Law of Large Numbers, $S_{n}/n\to 0$ almost surely.
Hence, almost surely, there exists $N$ such that $|S_{n}|/n\leq\frac{1}{2}$
for all $n\geq N$. Taking the consecutive indices $N,N+1,\ldots,M$
in the definition of the variation gives
\[
 V^{r}\left(\left\{\frac{S_{n}}{n^{1/p}}\right\}\right)^{r}
 \geq \sum_{n=N}^{M-1}
 \left|\frac{S_{n+1}}{(n+1)^{1/p}}-\frac{S_{n}}{n^{1/p}}\right|^{r}
 \geq \frac{1}{2^{r}}\sum_{n=N+1}^{M}\frac{1}{n^{r/p}}.
\]
Since $r\leq p$, the last sum diverges as $M\to\infty$.
\end{example}
Theorem \ref{thm:main} will follow from more general results on Banach spaces.

\subsection{Strong Laws of Large Numbers on Banach spaces}
For the remainder of this article, fix a separable Banach space
$(\BB,\norm{\cdot})$. For a sequence $\seq{X_n}$ of random variables in
$\BB$, write $S_n:=\sum_{i=1}^n X_i$. As in the real-valued case, for a
sequence $\seq{x_n}$ in $\BB$, an interval $I\subseteq\NN$ and $r\geq 1$,
we write
\[
    V^r(\seq{x_n};I)
    :=\sup_{n_1<\cdots<n_J,\,n_j\in I}
    \left(\sum_{j=1}^{J-1}\norm{x_{n_j}-x_{n_{j+1}}}^r\right)^{1/r}
\]
and $V^r(\seq{x_n}):=V^r(\seq{x_n};\NN^*)$.

Recall that, for $1\leq p\leq 2$, $\BB$ is of \emph{Rademacher type $p$}
if there is a constant $C$ such that, for every Rademacher sequence
\footnote{A Rademacher sequence is a sequence of i.i.d.\ random variables
taking the values $1$ and $-1$ with equal probability.}
$\seq{\varepsilon_n}$ and every $x_1,\ldots,x_n\in\BB$, we have
\begin{equation}\label{eqn:Woy:1}
       \EE\left(\left\|\sum_{i=1}^n x_i\varepsilon_i\right\|^p\right)
    \leq C\sum_{i=1}^n\norm{x_i}^p.
\end{equation}
Every Banach space is of type $1$ by the triangle inequality. A space of
type $q$ is also of type $p$ for every $1\leq p\leq q$
(cf.\ \cite[Proposition~9.12]{ledoux2013probability}).
For $1\leq p<2$, $\BB$ is of \emph{stable type $p$} if it is of type $q$
for some $q>p$. By a theorem of Maurey and Pisier, this is equivalent to the usual definition in terms of $p$-stable random variables (see \cite[Chapter 9]{ledoux2013probability}).

The more relevant characterisation of the Rademacher type for us, in this paper, is that the inequality \eqref{eqn:Woy:1} holds for general independent sequences of random variables and not just  Rademacher sequences. Concretely, $\BB$ is of Rademacher type $p$ if and only if
there is a constant $C$ such that, for every finite family of centred, independent
random variables $Y_1,\ldots,Y_n$ in $L_p(\BB)$, we have
\begin{equation}\label{eqn:Woy}
    \EE\left(\left\|\sum_{i=1}^n Y_i\right\|^p\right)
    \leq C\sum_{i=1}^n\EE(\norm{Y_i}^p).
\end{equation}
See \cite[Proposition~9.11]{ledoux2013probability} or
\cite[Proposition~10.38]{pisier:2016:martingales}.

Our first main Banach space Strong Law of Large Numbers result is that in the case of i.i.d.\ random variables, the Banach-space version of Theorem \ref{thm:main} characterises the spaces of stable type. 
\begin{theorem}\label{thrm:gen:deacosta}
Let $1\leq p<2$. The following are equivalent.
\begin{enumerate}
    \item[$(i)$] $\BB$ is of stable type $p$.
    \item[$(ii)$] For every $r>p$, there is a constant $C_{r,p}(\BB)$, depending on $r,p$ and the space $\BB$, such that for every $t>0$ and centred, i.i.d.\ sequence of $L_p(\BB)$ random variables,
    $\seq{X_n}$, we have
    \[
        \PP\left(V^r\left(\left\{\frac{S_n}{n^{1/p}}\right\}\right)>t\right)
        \le C_{r,p}(\BB)\frac{\EE(\norm{X_1}^p)}{t^p}.
    \]
    \item[$(iii)$] For every $r>p$ and every sequence $\seq{X_n}$ of centred,
    i.i.d.\ $L_p(\BB)$ random variables,
    \[
        V^r\left(\left\{\frac{S_n}{n^{1/p}}\right\}\right)<\infty
    \]
    almost surely.
\end{enumerate}
\end{theorem}
The proof is given in Section~\ref{subsec:proof:deacosta}.
 \begin{remark}
    The case $p =1$ is of particular interest. Mourier \cite{Mourier1953} was the first to show that the Strong Law of Large Numbers for i.i.d.\ random variables holds for all separable Banach spaces. Beck \cite{beck1962convexity} then introduced a geometric condition on Banach spaces, which is now known as $B$--convexity, which he showed characterises those spaces for which the Strong Law of Large Numbers holds for independent random variables with uniformly bounded variance. Pisier \cite{pisier1974uniformement} showed that $B$--convexity was actually equivalent to a space being of stable type 1 and so Theorem \ref{thrm:gen:deacosta} yields a new characterisation of $B$--convex spaces.
\end{remark}
Our result should be compared with de Acosta \cite{deacosta:1981:inequalities}, who showed that, for $1\leq p<2$, the Marcinkiewicz--Zygmund Strong Law of Large Numbers for i.i.d.\ $L_p(\BB)$ random
variables characterises Rademacher type $p$. 
\begin{theorem}[Theorem~4.1 of \cite{deacosta:1981:inequalities}]
\label{thrm:deacosta}
Let $1\leq p<2$. The following are equivalent.
\begin{enumerate}
    \item[$(i)$] $\BB$ is of type $p$.
    \item[$(ii)$] For every i.i.d.\ sequence $\seq{X_n}$ in
    $L_p(\BB)$ with $\EE(X_1)=0$,
    \[
        \frac{S_n}{n^{1/p}}\to 0
    \]
    almost surely.
\end{enumerate}
\end{theorem}

Th{\`a}nh asked whether the strong law in Theorem~\ref{thrm:deacosta}
still holds for pairwise i.i.d.\ random variables in a space of Rademacher
type $p$ \cite[Remark~3.1]{thanh:2023:hsu}. The following
example gives a negative answer for every $1<p<2$, even for bounded random
variables in a space of type $2$.

\begin{example}\label{ex:than:false}
Let $1<p\le2$ and $p':=p/(p-1)<q<\infty$. There exists a sequence of centred, bounded,
pairwise i.i.d.\ $\BB=\ell_q$-valued random variables $\seq{X_n}$ with
\[
    \frac{\|S_n\|}{n^{1/p}}\longrightarrow\infty.
\]
Since $q>2$, the space $\ell_q$ is of type $2$, and hence of type $p$.
\end{example}
In this article, we study Th{\`a}nh's question further. We shall show that Theorem \ref{thm:main} extends to Banach spaces for which \eqref{eqn:Woy} holds for a sequence of pairwise independent random variables, motivating the following definitions. 
\begin{definition}\label{def:new:space}
Let $1\leq p\leq 2$.
\begin{enumerate}
    \item[$(i)$] We say that $\BB$ is of \emph{pairwise type $p$} if
    \eqref{eqn:Woy} holds for every finite family of centred, pairwise independent
    $L_p(\BB)$ random variables.
    \item[$(ii)$] If $p<2$, then we say that $\BB$ is of \emph{pairwise stable type $p$} if it
    is of pairwise type $q$ for some $q>p$.
    \item[$(iii)$] We say that $\BB$ is of \emph{pairwise MZ type $p$} if, for every
    sequence $\seq{X_n}$ of centred, pairwise i.i.d.\ $L_p(\BB)$ random variables, we have
    \[
        \frac{S_n}{n^{1/p}}\to 0
    \]
    almost surely.
    \item[$(iv)$] We say that $\BB$ is of \emph{pairwise VMZ type $p$} if, for every
    sequence $\seq{X_n}$ of centred, pairwise i.i.d.\ $L_p(\BB)$ random variables and every $r>p$, we have
    \[
        V^r\left(\left\{\frac{S_n}{n^{1/p}}\right\}\right)<\infty
    \]
    almost surely.
\end{enumerate}
\end{definition}
Our next result on the Strong Law of Large Numbers on Banach spaces is the following relationship between the notions in Definition \ref{def:new:space}.
\begin{theorem}\label{thrm:main:banach}
Let $1\leq p<2$. Each of the following conditions implies the next.
\begin{enumerate}
    \item[(i)] $\BB$ is of pairwise stable type $p$.
    \item[(ii)] $\BB$ is of pairwise VMZ type $p$.
    \item[(iii)] $\BB$ is of pairwise MZ type $p$.
    \item[(iv)] $\BB$ is of pairwise type $p$.
\end{enumerate}
\end{theorem}
The first implication admits the following quantitative strengthening.
\begin{theorem}\label{thrm:quant:main:banach}
Let $1\leq p<2$ and suppose $\BB$ is of pairwise type $q$ for some $q > p$. For every $r > p$ there is a constant $C_{r,q,p}(\BB)$ such that, for every $t>0$ and centred, pairwise i.i.d.\ sequence of $L_p(\BB)$ random variables, $\seq{X_n}$,  we have
\[
    \PP\left(V^r\left(\left\{\frac{S_n}{n^{1/p}}\right\}\right)\geq t\right)
    \le C_{r,q,p}(\BB)\frac{\EE(\norm{X_1}^p)}{t^p}.
\]
\end{theorem}
 Since $\RR$ is a Hilbert space,
it is of pairwise stable type $p$ for every $1\leq p<2$.
Taking $\BB=\RR$ in Theorem~\ref{thrm:quant:main:banach} therefore gives
Theorem~\ref{thm:main}.

We now study some further properties of pairwise type.
\begin{theorem}
\label{rem:ex:pairwise}
We have the following properties for pairwise type.
\begin{enumerate}
\item[$(i)$] If $\BB$ is of pairwise type $q$, then $\BB$ is of pairwise type $p$ for
every $1\leq p<q$.
\item[$(ii)$] $\BB$ is of pairwise type 2 if and only if it is isomorphic to a Hilbert space.

\item[$(iii)$]  Let $(Y,H)$ be a compatible
couple of Banach spaces, so that both are continuously embedded in a common
Hausdorff topological vector space. If $H$ is a Hilbert space, then
for every $0\leq\theta\leq1$ the complex interpolation space\footnote{For
a complex couple and $0<\theta<1$, let
$\Sigma:=\{z\in\mathbb C:0\leq\Re z\leq1\}$. Then $B_\theta$ consists of
the values $F(\theta)$ of bounded continuous functions $F:\Sigma\to Y+H$
which are analytic in the interior and for which $t\mapsto F(it)$ and
$t\mapsto F(1+it)$ are continuous and tend to $0$ as $|t|\to\infty$ in
$Y$ and $H$, respectively. Its norm is
\[
    \|x\|_{B_\theta}
    :=\inf_{F(\theta)=x}\max\left\{\,
        \sup_{t\in\mathbb R}\|F(it)\|_Y,
        \sup_{t\in\mathbb R}\|F(1+it)\|_H
    \right\}.
\]
See \cite[Definition~C.2.3 and Proposition~C.2.4]{hytonen2016analysisI}.
We set $B_0:=Y$ and $B_1:=H$. For a real couple, we take the subspace of
$[Y_{\mathbb C},H_{\mathbb C}]_\theta$ fixed by complex conjugation,
using the standard complexification (cf.\ \cite[Section B4]{hytonen2016analysisI}).}, $B_\theta:=[Y,H]_\theta$ is of pairwise type $p_\theta:=2/(2-\theta)$.

\item[$(iv)$] For $1\leq q\leq 2$, the space $\ell_q$ is of
pairwise type $q$. For $2<q<\infty$, the space $\ell_q$ is of pairwise type $p$
if and only if $1\leq p\leq q':=q/(q-1)$.
\end{enumerate}
\end{theorem}
We give the construction in Example~\ref{ex:than:false} and the proof of Theorem ~\ref{rem:ex:pairwise} in
Section~\ref{subsec:pairwise-examples}.
\begin{remark}
We make the following remarks about Theorem \ref{rem:ex:pairwise}: 
\begin{enumerate} 
\item[$(i)$] For ordinary Rademacher type, a space of type $2$ need not be a Hilbert space, as the example of $\ell_3$ shows.
\item[$(ii)$] For $1\le q\le 2$, it is clear that $\ell_q$ cannot be of pairwise type greater than $q$ as it is known that it is not of Rademacher type greater than $q$. 
\item[$(iii)$] Theorem \ref{rem:ex:pairwise} implies that $\ell_3$ is of pairwise
type $3/2$ and fails to have pairwise type $p$ for $3/2<p\leq 2$,
even though it is of Rademacher type $2$.
\item[$(iv)$] As a by-product of the proof of $(i)$ and $(iii)$ of Theorem \ref{rem:ex:pairwise}, we obtain a von Bahr--Esseen
inequality for centred, pairwise independent random variables in a Hilbert
space, with a constant bounded uniformly in $1\le p\le 2$ (see Remark~\ref{rem:vBE}).
Pinelis~\cite{pinelis2022multidimensional} asked for such a constant; to our
knowledge, his question had previously been answered only on
MathOverflow~\cite{fedjaMO432247}.
\end{enumerate}
\end{remark}

We also have a characterisation of when $\ell_q$ satisfies the Marcinkiewicz--Zygmund Strong Law of Large Numbers for pairwise i.i.d.\ random variables.
\begin{corollary}\label{cor:lq}
Let $1\le q<\infty$ and set $q^*:=\min\{q,q'\}$, with the convention
$1':=\infty$. Let $1\le p<2$.
\begin{enumerate}
  \item[(i)] If $p<q^*$, then $\ell_q$ is of pairwise VMZ type $p$, and hence of
  pairwise MZ type $p$.
  \item[(ii)] If $p>q^*$, then $\ell_q$ is not of pairwise MZ type $p$, and hence
  not of pairwise VMZ type $p$.
\end{enumerate}
In particular, $\ell_2$ is of pairwise VMZ type $p$ for every $1\le p<2$.
\end{corollary}

\begin{proof}
By Theorem~\ref{rem:ex:pairwise}$(iv)$, we have $\ell_q$ is of pairwise type $p$ if and only if
$1\le p\le q^*$.
\begin{enumerate}
    \item[$(i)$]If $p<q^*$, then $\ell_q$ is of pairwise type $q^*>p$, that is, of
pairwise stable type $p$. Thus, by $(i)\implies(ii)$ of
Theorem~\ref{thrm:main:banach}, $\ell_q$ is of pairwise VMZ type $p$. Implication $(ii)\implies(iii)$ yields that it is also of pairwise MZ type $p$.
\item[$(ii)$]  If $p>q^*$, then $\ell_q$ is not of pairwise type $p$. So
implication $(iii)\implies(iv)$ of Theorem~\ref{thrm:main:banach} yields that it is not of pairwise MZ type
$p$. By $(ii)\implies(iii)$, it is not of pairwise VMZ type $p$ either.
\end{enumerate}

Finally, $q^*=2$ for $q=2$, so $(i)$ applies to $\ell_2$ for every
$1\le p<2$.
\end{proof}
For comparison, let $2<q<\infty$. Then $\ell_q$ is of Rademacher type $2$,
hence of stable type $p$ for every $p<2$. So by Theorem~\ref{thrm:gen:deacosta}, every centred
i.i.d.\ sequence in $L_p(\ell_q)$ satisfies the variational strong law for every
$1\le p<2$. Pairwise independence therefore lowers the threshold from $2$ to
$q'$; for $\ell_4$, for instance, it drops to $4/3$.

\begin{remark}\label{rem:lq-endpoint}
For $q\ne2$, Corollary~\ref{cor:lq} leaves only the case $p=q^*$.
\begin{enumerate}
  \item[$(i)$] For $q=1$ it is clear. The space
  $\ell_1$ is of pairwise MZ type $1$, because Etemadi's strong law
  \cite{etemadi1981elementary} extends to every separable Banach space. On the other hand, $\ell_1$ is not of pairwise VMZ type $1$. It is not B-convex, so
  by Theorem~\ref{thrm:gen:deacosta} the variational strong law already fails for i.i.d.\ sequences.
  \item[$(ii)$] For $1<q<2$, the space $\ell_q$ is not of pairwise VMZ type $q$. It
  is not of stable type $q$, so by Theorem~\ref{thrm:gen:deacosta} the variational law already
  fails for i.i.d.\ sequences. We leave to future investigation the question of whether $\ell_q$ is of pairwise MZ type $q$. For i.i.d.\ sequences, the
  Marcinkiewicz--Zygmund Strong Law of Large Numbers does hold there, by
  de Acosta's theorem, since $\ell_q$ is of Rademacher type $q$. We also leave what happens in the case $p=q'$, when $2<q<\infty$ and the relationship between pairwise type and other geometric properties of Banach spaces, such as Fourier type, to future investigations. In particular, one could investigate whether pairwise type can be recovered as a $\Phi$-type, for some orthonormal system $\Phi$ (see \cite[Definition 7.1]{garcia1998vector}, for example). 
\end{enumerate}
\end{remark}
In \cite{rio:1995:vitesses}, Rio proved a Marcinkiewicz--Zygmund Strong Law of Large Numbers for a more general class of sequences than the pairwise i.i.d.\ ones.

In many proofs of the Strong Law of Large Numbers, the assumption of identical distribution can be weakened. What replaces it depends on how the common distribution is used in the proof, often through the distributions of the truncations. Rio found an approach to the Strong Law of Large Numbers in which the identical distribution assumption plays only a minor role. The assumptions that replace it are simple to state and allow one to treat a large class of naturally occurring stochastic processes whose random variables need not be identically distributed. One can turn to \cite{rio:1995:vitesses} for interesting examples of his result that naturally occur in the literature.

Our final result on the Strong Law of Large Numbers on Banach spaces is a variational strengthening of Rio's Strong Law of Large Numbers for generalised truncations without additional assumptions on the space. Suppose that we have a sequence of centred $\BB$-valued random variables $\seq{X_n}$. For each
$u\geq 1$, let $\seq{X_i(u)}$ be a sequence of random variables in
$L_2(\BB)$. We assume that there are a nonnegative real-valued random
variable $X$ and a constant $C_0\geq 1$ such that, for every $i$ and
$u\geq 1$,
\begin{equation}\tag{$H1_\BB$}\label{H1B}
    \EE(\|X_i-X_i(u)\|)\leq C_0\EE\bigl(X\1_{\{X>u\}}\bigr),
\end{equation}
and, for $1\leq v\leq u$ and all nonnegative integers $m,n$,
\begin{equation}\tag{$H2_\BB$}\label{H2B}
\begin{aligned}
    &\EE\left(\left\|\sum_{i=m+1}^{m+n}
        \bigl(X_i(u)-\EE(X_i(u))\bigr)\right\|^2\right)\\
    &\qquad
    +\operatorname{Var}\left(\sum_{i=m+1}^{m+n}\|X_i(u)-X_i(v)\|\right)
    \leq C_0 n\EE(X^2\wedge u^2).
\end{aligned}
\end{equation}

\begin{theorem}\label{thm:intro-rio-banach}
Let $1<p<2$ and $r>p$. Suppose that $\seq{X_i}$, the truncations
$\seq{X_i(u)}$, the random variable $X$ and the constant $C_0$ satisfy
\eqref{H1B} and \eqref{H2B}. If $\EE(X^p)<\infty$, then, for every $t>0$,
\[
    \PP\left(V^r\left(\left\{\frac{S_n}{n^{1/p}}\right\}\right)\geq t\right)
    \lesssim_{p,r}\frac{C_0\EE(X^p)}{t^p\wedge t^2}.
\]
\end{theorem}
When $\BB=\RR$, \eqref{H1B} and \eqref{H2B} are exactly Rio's conditions (H1) and (H2)
from~\cite{rio:1995:vitesses}, under which Rio showed that $S_n/n^{1/p}\to0$ almost surely
whenever $\EE(X^p)<\infty$. Theorem~\ref{thm:intro-rio-banach} makes no assumption on the geometry
of $\BB$; instead, the geometry enters through the first term in \eqref{H2B}. For
example, the usual truncations $X_i(u):=X_i1_{\{\|X_i\|\le u\}}$ satisfy
\eqref{H1B} and \eqref{H2B} for pairwise i.i.d.\ sequences in a Hilbert space, with
$X=\|X_1\|$, and for independent centred sequences in a space of Rademacher
type~$2$ satisfying $\PP(\|X_i\|>u)\le\PP(X>u)$ for all $i$ and $u>0$. However, \eqref{H2B} fails for the bounded pairwise i.i.d.\ sequences
of Example~\ref{ex:than:false}.

Our approach loosely follows that of~\cite{jones:1998:oscillation}. We use ideas from Rio's
proof~\cite{rio:1995:vitesses} and from~\cite[Theorem 33]{kachurovskii:96:convergence} to avoid the harmonic analysis used
in~\cite{jones:1998:oscillation}. The geometry of $\BB$ enters through the moment bound~\eqref{eq:U:type:p} in
Lemma~\ref{lem:U}, and pairwise independence through the counting argument in
Lemma~\ref{lem:W}.

In Section~6, we turn our weak-type bounds into quantitative information on
the convergence. Since finite $r$-variation controls the number of
$\varepsilon$-fluctuations, Theorems~\ref{thrm:quant:main:banach} and~\ref{thm:intro-rio-banach} give bounds on the number
of fluctuations of $\{S_n/n^{1/p}\}$ (Corollaries~\ref{cor:main:fluc} and~\ref{cor:rio:fluc}) and learnable
rates of uniform convergence (Corollaries~\ref{cor:main:learn} and~\ref{cor:rio:learn}). For real-valued
pairwise i.i.d.\ random variables and $p=1$, this improves the prior results of the author \cite{neri:unpub:2026:oscillations,neri:2026:oscillations}.

\section{Properties of the variation seminorm}
Here, we review the properties of the variation seminorm that we shall use freely throughout this article.

\begin{lemma}\label{lem:subadditivity}
Suppose $r\geq1$, $I \subseteq \NN$ is an interval, and  $\seq{x_n}$ and $\seq{y_n}$ are sequences in $\BB$. Then,
\[
V^r(\seq{x_n+y_n};I)\leq V^r(\seq{x_n};I)+V^r(\seq{y_n};I).
\]
\end{lemma}

\begin{proof}
Let $n_1<\cdots<n_J$ in $I$ be given.  Minkowski's inequality yields
\begin{align*}
 \left(
 \sum_{j=1}^{J-1}
 \|(x_{n_j}+y_{n_j})-(x_{n_{j+1}}+y_{n_{j+1}})\|^r
 \right)^{1/r} \le
 \left(\sum_{j=1}^{J-1}\|x_{n_j}-x_{n_{j+1}}\|^r\right)^{1/r}
 +
 \left(\sum_{j=1}^{J-1}\|y_{n_j}-y_{n_{j+1}}\|^r\right)^{1/r}.
\end{align*}
The first term is bounded by $V^r(\seq{x_n};I)$ and the second by $V^r(\seq{y_n};I)$.
Taking the supremum over all sequences proves the result.
\end{proof}

\begin{lemma}\label{lem:monotone-r}
Suppose $1\leq r\leq s$, $I \subseteq \NN$ is an interval, and  $\seq{x_n}$ is a sequence in $\BB$. Then,
\[
 V^s(\seq{x_n};I)\leq V^r(\seq{x_n};I).
\]
\end{lemma}

\begin{proof}
This follows from the fact that the  $\ell^s$-norm of a sequence is at most its  $\ell^r$-norm.  
\end{proof}

\begin{lemma}\label{lem:ellr-control}
Suppose $r\geq1$, and  $\seq{x_n}$ is a sequence in $\BB$. Then,
\[
V^r(\seq{x_n})\leq2\left(\sum_{n}\|x_n\|^r\right)^{1/r}.
\]
\end{lemma}

\begin{proof}
First note that, for every $a,b\in\BB$,
\[
 \|a-b\|^r\leq 2^{r-1}\bigl(\|a\|^r+\|b\|^r\bigr).
\]
Thus, for any  $n_1<\cdots<n_J$, we have
\begin{align*}
 \sum_{j=1}^{J-1}\|x_{n_j}-x_{n_{j+1}}\|^r
\leq
 2^{r-1}
\sum_{j=1}^{J-1}\|x_{n_j}\|^r+\|x_{n_{j+1}}\|^r
\leq2^r\sum_{n}\|x_n\|^r,
\end{align*}
Taking the $r$-th root and then the supremum proves the lemma.
\end{proof}

\begin{lemma}\label{lem:zero-gluing}
Suppose $r\geq1$ and $\seq{x_n}$ is a sequence in $\BB$. Let
$m_{0}<m_{2}<\cdots$ and set $I_{k}:=[m_{k};m_{k+1})$.
If $x_{m_{k}}=0$ for every $k$, then
\[
 V^{r}(\seq{x_{n}};[m_{0};\infty))^{r}
 \lesssim_{r}\sum_{k=0}^{\infty}V^{r}(\seq{x_{n}};I_{k})^{r}.
\]
The same conclusion holds on $[m_{0};m_{K})$ with the sum over $0\leq k<K$.
\end{lemma}

\begin{proof}
For $r=2$, this is precisely equation (2.8) of \cite{jones:1998:oscillation}. We get the result for $r \ge 1$ by essentially arguing in the same way. 

Fix $n_{1}<\cdots<n_{J}$ in the stated interval. The sum of $\|x_{n_{j+1}} - x_{n_{j}}\|^r$ over all $j$ with $n_{j+1}$ and $n_j$ both in the same interval, $I_k$,  is bounded by $V^r(\seq{x_n};I_k)^r$. If we have $n_{j}\in I_k$ and $n_{j+1}\in I_\ell$ with $k<\ell$, then
\[
 \|x_{n_j}-x_{n_{j+1}}\|^r
 \lesssim_r\|x_{n_{j+1}}\|^r+\|x_{n_j}\|^r.
\]
Since $x_{m_k}=x_{m_\ell}=0$, we must have 
\[
\|x_{n_j}\|\leq V^r(\seq{x_n};I_k) \mbox{ and }
 \|x_{n_{j+1}}\|\leq V^r(\seq{x_n};I_\ell).
\]
Since each such index $n_j$ can be counted at most twice over all such indices that have neighbors in different intervals, the sum of $\|x_{n_{j+1}} - x_{n_{j}}\|^r$ over all such indices is bounded by 
\[
 2^r\sum_{k=0}^\infty V^r(\seq{x_n};I_k)^r
\]
and the result follows.
\end{proof}

\begin{lemma}\label{lem:weight}
Suppose $r\geq1$ and  $0\leq a<b$. If $\seq{x_n}$ is a sequence in $\BB$ with $x_0=0$ and $\seq{w_n}$ is a nonnegative sequence that is decreasing on $[a;b)$. Then
\[
 V^r(\seq{w_nx_n};[a;b))
 \leq
 2w_aV^r(\seq{x_n};[0;b)).
\]
\end{lemma}

\begin{proof}
Fix $a\leq n_1<\cdots<n_J<b$.  For every $j$,
\begin{align*}
 w_{n_j}x_{n_j}-w_{n_{j+1}}x_{n_{j+1}}
 &=w_{n_j}(x_{n_j}-x_{n_{j+1}})
 +(w_{n_j}-w_{n_{j+1}})x_{n_{j+1}}.
\end{align*}
Thus, from the fact that $\seq{w_n}$ is decreasing and Minkowski’s inequality, we have 
\begin{align*}
 &\left(\sum_{j=1}^{J-1}
 \|w_{n_j}x_{n_j}-w_{n_{j+1}}x_{n_{j+1}}\|^r\right)^{1/r}\\
 &\quad\leq
 \sup_{0\leq n<b}\|x_n\|
 \left(\sum_{j=1}^{J-1}(w_{n_{j}}-w_{n_{j+1}})^r\right)^{1/r} + w_a\left(\sum_{j=1}^{J-1}\|x_{n_j}-x_{n_{j+1}}\|^r\right)^{1/r}
 \\
 &\quad\leq \sup_{0\leq n<b}\|x_n\|
 \sum_{j=1}^{J-1}(w_{n_{j}}-w_{n_{j+1}})+w_aV^r(\seq{x_n};[0;b))\\
 &\quad\leq
 w_a\sup_{0\leq n<b}\|x_n\| +w_aV^r(\seq{x_n};[0;b)).
\end{align*}
By considering the partition $0,n$ for $0<n<b$, we have
\[
 \sup_{0\leq n<b}\|x_n\| \le  \sup_{0\leq n<b}\|x_n-x_0\| +\|x_0\|
 \leq V^r(\seq{x_n};[0;b)),
\]
using that $x_0=0$. Taking the supremum over the partition proves the result.
\end{proof}

\begin{lemma}\label{lem:residual-tv}
Suppose $1\leq a<b$. If $\seq{Y_n}$ is a sequence in $\BB$ and $\seq{w_n}$ is a nonnegative sequence that is decreasing on $[a;b)$. Then, writing $R_n=\sum_{i=1}^nY_i$, 
\[
  V^1(\seq{w_nR_n};[a;b))
 \leq
 2w_a\sum_{i=1}^b\|Y_i\|.
\]
\end{lemma}

\begin{proof}
It suffices to estimate the variation over consecutive indices, since each increment of a partition telescopes over a disjoint interval. Since
$R_{n+1}=R_n+Y_{n+1}$,
\[
 w_{n+1}R_{n+1}-w_nR_n
 =w_{n+1}Y_{n+1}+(w_{n+1}-w_n)R_n.
\]
Therefore
\begin{align*}
 \sum_{n=a}^{b-2}\|w_{n+1}R_{n+1}-w_nR_n\|
 &\leq
 w_a\sum_{n=a}^{b-2}\|Y_{n+1}\|
 +
 \sum_{n=a}^{b-2}(w_n-w_{n+1})\|R_n\|
 \\
 &\leq
 w_a\sum_{i=1}^{b}\|Y_i\|
 +(w_a-w_{b-1})\sup_{n<b}\|R_n\|
 \\
 &\leq
 2w_a\sum_{i=1}^{b}\|Y_i\|
\end{align*}
and the result follows.
\end{proof}

\section{The identically distributed case}
\label{sec:pairwise}

Throughout this section, fix $1\le p<r\le 2$ and a sequence of identically distributed $L_p(\BB)$ random variables $\seq{X_n}$ with $\EE(X_i) = 0$ for all $i \in \NN$. Furthermore, we shall write 
\[
S_n := \sum_{i=1}^nX_i \mbox{ and } B_n:= \frac{S_n}{n^{1/p}}.
\]
In addition, we fix $\tau>0$ and for every $M\geq0$, set $a_M:=\tau2^{M/p}$. Set
\[
 Z_{i,M}
 :=
 X_i\1_{\{\|X_i\|\leq a_M\}}
 -\EE\left(X_i\1_{\{\|X_i\|\leq a_M\}}\right)\mbox{ and }  S_{n,M}:=\sum_{i=1}^nZ_{i,M}
\]
Finally, set 
\[
 Y_{i,M}
 :=
 X_i\1_{\{\|X_i\|>a_{M}\}}
 -\EE\left(X_i\1_{\{\|X_i\|>a_{M}\}}\right)\mbox{ and }  R_{n,M}:=\sum_{i=1}^nY_{i,M}
\]
and 
\[
 T_N(\tau)
 :=
 2^{-N/p}V^r(S_{n,N};[0;2^N)).
\]
\begin{proposition}
\label{prop:QR:decomp}
We have   
\begin{equation}\label{eq:global-p>1}
 V^r(\seq{B_n})
 \lesssim_{p,r}\mathcal{Q}_\tau+\mathcal{R}_\tau,
\end{equation}
where 
\[
 \mathcal{R}_\tau
 :=
 \sum_{N=0}^\infty
 2^{-N/p}\sum_{i=1}^{2^{N+1}}\|Y_{i,N+1}\| \mbox{ and } \mathcal{Q}_\tau
 :=\left(\sum_{N=0}^\infty T_N(\tau)^r\right)^{1/r}.
\]
\begin{proof}
Following the approach of \cite{jones:1998:oscillation}, we define
\[
 D_n:=B_{2^{N}}  \mbox{ for } N \mbox{ with } n \in [2^{N};2^{N+1}) 
\]
and set
\[
 E_n:=B_n-D_n.
\]
Then, Lemma~\ref{lem:subadditivity} yields 
\[
 V^r(\seq{B_n}) \le   V^r(\seq{E_n}) +  V^r(\seq{D_n}).
\]
We show that 
\[
V^r(\seq{E_n})\lesssim_{p,r}  \mathcal{R}_\tau + \mathcal{Q}_\tau
\mbox{ and } V^r(\seq{D_n})\lesssim_{p,r}  \mathcal{R}_\tau + \mathcal{Q}_\tau
\]
and then the result will follow. Since $\EE(X_i)=0$, we have, for each $n, N$
\begin{equation*}
 S_n=S_{n,N+1}+R_{n,N+1}.
\end{equation*}
Furthermore, $E_{2^{N}}=0$ and $V^r(\seq{E_n};[2^{N};2^{N+1}))=V^r(\seq{B_n};[2^{N};2^{N+1}))$ for every $N \in \NN$. Hence, Lemma \ref{lem:zero-gluing} gives
\[
 V^r(\seq{E_n})^r
 \lesssim_r \sum_{N=0}^\infty V^r(\seq{B_n};[2^N;2^{N+1}))^r.
\]
Now, Lemma~\ref{lem:subadditivity} yields 
\begin{align*}
    V^r(\seq{B_n};[2^N;2^{N+1})) &\le V^r\left(
 \left\{\frac{S_{n,N+1}}{n^{1/p}}\right\};[2^N;2^{N+1})
 \right) + V^r\left(
 \left\{\frac{R_{n,N+1}}{n^{1/p}}\right\};[2^N;2^{N+1})
 \right) \\
 &\le2\left(2^{-N/p}
 V^r(S_{n,N+1};[0;2^{N+1}))+2^{-N/p}\sum_{i=1}^{2^{N+1}}\|Y_{i,N+1}\|\right)\\
 &= 2\left(2^{1/p}T_{N+1}(\tau) + 2^{-N/p}\sum_{i=1}^{2^{N+1}}\|Y_{i,N+1}\|\right) 
\end{align*}
We use Lemmas, \ref{lem:monotone-r}, \ref{lem:weight}, and \ref{lem:residual-tv} to obtain the second inequality. Thus, Minkowski's inequality yields
\begin{align*}
  \left(\sum_{N=0}^\infty V^r(\seq{B_n};[2^N;2^{N+1}))^r\right)^{1/r}  \lesssim_p \left(\sum_{N=0}^\infty T_N(\tau)^r\right)^{1/r}
 +\sum_{N=0}^\infty
 2^{-N/p}\sum_{i=1}^{2^{N+1}}\|Y_{i,N+1}\|.
\end{align*}

So we have 
\[
V^r(\seq{E_n})\lesssim_{p,r}  \mathcal{R}_\tau + \mathcal{Q}_\tau.
\]
Now, it is clear that
\[
V^r(\seq{D_n}) = V^r(\seq{B_{2^{N-1}}}).
\]
Furthermore, we have, for each $N \in \NN$,
\[
 B_{2^{N}}
 =2^{-N/p}S_{2^N,N+1}
 +2^{-N/p}R_{2^N,N+1}.
\]
Now,
\begin{align*}
 \label{eq:endpoint-core}
 2^{-N/p}\|S_{2^N,N+1}\|
&\leq  2^{-N/p}\|S_{2^N,N+1} -S_{0,N+1}\|+ 2^{-N/p}\|S_{0,N+1}\|\\
&\le
 2^{-N/p}V^r(S_{n,N+1};[0;2^{N+1}))
=2^{1/p}T_{N+1}(\tau).
\end{align*}
and 
\[
 \sum_{N=0}^\infty2^{-N/p}\|R_{2^N,N+1}\|
 \leq\mathcal{R}_\tau,
\]

thus, Lemmas \ref{lem:ellr-control}, \ref{lem:subadditivity} and Minkowski's inequality imply that
\[
V^r(\seq{D_n}) = V^r(\seq{B_{2^{N-1}}})\lesssim_{p,r} \mathcal{R}_\tau + \mathcal{Q}_\tau  
\]
and we are done.
\end{proof}

\end{proposition}
So Proposition \ref{prop:QR:decomp} allows us of reducing the problem to bounding the variaition of $\seq{B_n}$ to bounding $\mathcal{Q}_\tau$ and $\mathcal{R}_\tau$. We start with $\mathcal{Q}_\tau$. For $N \in \NN$, an integer $0\le i< 2^N$ and $0\le M\le N$, set
$i_M:=2^M\floor{2^{-M}i}$ which is the largest multiple of $2^M$ at most $i$. Following \cite{rio:1995:vitesses}, we have, 
\begin{equation}\label{eq:bass-identity}
 S_{i,N}
 =\sum_{M=0}^{N-1}(S_{i_M,M}-S_{i_{M+1},M})
  +\sum_{M=1}^{N}
   (S_{i,M}-S_{i,M-1}-S_{i_{M},M}+S_{i_{M},M-1}).
\end{equation}
The above equality follows by expanding both sums and using the facts that $i_0=i$ and that, since $i < 2^N$, $i_N=0$.
For $0\leq M<N$ and $i<2^N$ define
\[
 U_{M,N}(i):=S_{i_M,M}-S_{i_{M+1},M},
\]
and for $1\leq M\le N$ and $i<2^N$ define
\[
 W_{M,N}(i)
 :=
 S_{i,M}-S_{i,M-1}
 -S_{i_M,M}+S_{i_M,M-1}.
\]
Thus, for $i<2^N$, we have 
\[
 S_{i,N}
 =\sum_{M=0}^{N-1}U_{M,N}(i)
 +\sum_{M=1}^{N}W_{M,N}(i).
\]
So far, we have not used pairwise independence or any assumptions of the Banach space $\BB$. Pairwise independence will be crucial when we control the variation norm of $W_{M,N}(i)$. 

\begin{lemma}\label{lem:U}
Suppose for all $n \in \NN$ and finite intervals of natural numbers $I$ we have 
\begin{equation}
    \label{eq:U:type:p}
     \EE\left(\left\|\sum_{j\in I}Z_{j,n}\right\|^r\right)
 \lesssim_{r,\BB} |I|\EE\left(\|Z_{1,n}\|^r\right).
\end{equation}
Then, for $0\leq M<N$ and $1\le p<r\leq2$, we have 
\begin{equation}\label{eq:U-bound}
 2^{-N/p}\|V^r(\seq{U_{M,N}(i)};[0;2^N))\|_{L_r}
 \lesssim_{r,\BB} 2^{-\theta(N-M)/r}h_M^{1/r}
\end{equation}
and
\begin{equation}\label{eq:h-sum}
 \sum_{M=0}^\infty h_M
 \lesssim_{r,p} \tau^{r-p}\EE(\|X_1\|^p)
\end{equation}
where
\[
 \theta:=\frac rp-1>0,
 \mbox{ and }
 h_M:=2^{-\theta M}\EE(\|Z_{1,M}\|^r).
\]
\end{lemma}
\begin{proof}
 Fix $i \in [0;2^N)$ and take $0 \le b < 2^{N-M-1}$ such that $i \in I_b:= [b2^{M+1};(b+1)2^{M+1})$. Now, recalling that $i_M$ is the largest multiple of $2^M$ at most $i$, we have that if  $i \in I_b^{-}:= [b2^{M+1};b2^{M+1} + 2^M)$ then $i_M=i_{M+1}=b2^{M+1}$. In this case $U_{M,N}(i)=0$. For $i \in I_b^+:=  [b2^{M+1} + 2^M;(b+1)2^{M+1})$, we have $ i_M=b2^{M+1}+2^M$ and $i_{M+1}=b2^{M+1}$ and so $U_{M,N}(i)$ is the constant
\[
 Q_{b,M}
 :=
\sum_{j=b2^{M+1}+1}^{b2^{M+1}+2^M}Z_{j,M}.
\]
Then if $i+1 \in I_{b+1}$, $U_{M,N}(i+1)$ returns to zero. Thus, for any  $n_1<\cdots<n_J<2^N$, to maximise 
\[
\|U_{M,N}(n_j)-U_{M,N}(n_{j+1})\|^r
\]
for some $b <2^{N-M-1}$, we must either have $n_{j} \in I_b^-$ and $n_{j+1}\in I_b^+$ or $n_{j} \in I_b$ and $n_{j+1} \in I_c$  for some $b<c< 2^{N-M-1}$. In the first case
\[
\|U_{M,N}(n_j)-U_{M,N}(n_{j+1})\|^r =\|Q_{b,M}\|^r
\]
and in the second case
\[
\|U_{M,N}(n_j)-U_{M,N}(n_{j+1})\|^r \lesssim_r \|Q_{b,M}\|^r + \|Q_{c,M}\|^r. 
\]
Thus,
\begin{align*}
 \sum_{j=1}^{J-1}\|U_{M,N}(n_j)-U_{M,N}(n_{j+1})\|^r
\lesssim_r\sum_{b<2^{N-M-1}}\|Q_{b,M}\|^r.
\end{align*}
Thus, we have,
\[
 V^r(\seq{U_{M,N}(i)};[0;2^N))^r
 \lesssim_r
 \sum_{b<2^{N-M-1}}\|Q_{b,M}\|^r.
\]
Now, \eqref{eq:U:type:p} yields
\[
 \EE\left(\|Q_{b,M}\|^r\right)
 \lesssim_{r,\BB} 2^M\EE\left(\|Z_{1,M}\|^r\right).
\]
So
\[
 \EE\left(V^r(\seq{U_{M,N}(i)};[0;2^N))^r\right)
 \lesssim_{r,\BB} 2^N\EE\left(\|Z_{1,M}\|^r\right).
\]
Thus, 
\begin{align*}
 2^{-Nr/p}\norm{V^r(\seq{U_{M,N}(i)};[0;2^N))}_{L_r}^r
 &\lesssim_{r,\BB}  2^{-\theta N}\EE\left(\|Z_{1,M}\|^r\right)= 2^{-\theta(N-M)}h_M
\end{align*}
taking $r$th roots gives \eqref{eq:U-bound}.

Now,
\[
\EE(\|Z_{1,M}\|^r) = \EE(\|X_1\1_{\{\|X_1\|\leq a_M\}}
 -\EE\left(X_1\1_{\{\|X_1\|\leq a_M\}}\right)\|^r)
 \lesssim_r \EE(\|X_1\|^r\1_{\{\|X_1\|\leq a_M\}}).
\]
Thus, we have, 
\begin{align*}
 \sum_{M=0}^\infty h_M\lesssim_r \sum_{M=0}^\infty 2^{-\theta M}\EE(\|X_1\|^r\1_{\{\|X_1\|\leq a_M\}})
 &=\EE\left(
 \|X_1\|^r
 \sum_{\{M:\,\|X_1\|\leq\tau2^{M/p}\}}2^{-\theta M}
 \right).
\end{align*}
Fix $x\in\BB$. Let $M(x)$ be the least nonnegative integer satisfying
$\|x\|\leq\tau2^{M(x)/p}$.  Then
\[
\|x\|^r
 \sum_{\{M:\,\|x\|\leq\tau2^{M/p}\}}2^{-\theta M}=\|x\|^r \sum_{M\geq M(x)}2^{-\theta M}
 \lesssim_{r,p}\|x\|^r2^{-\theta M(x)}
 \leq \|x\|^r\left(\frac{\|x\|}{\tau}\right)^{-p\theta}=\tau^{r-p}\|x\|^p.
\]
The above implies 
\[
\EE\left(\|X_1\|^r\sum_{\{M:\,\|X_1\|\leq\tau2^{M/p}\}}2^{-\theta M}\right) \lesssim_{r,p} \tau^{r-p}\EE(\|X_1\|^p)
\]
and \eqref{eq:h-sum} follows.
\end{proof}
\begin{lemma}\label{lem:W}
Suppose $\seq{X_n}$ are pairwise independent. Then, for $1\leq M\leq N$, we have
\begin{align}
 &2^{-N/p}\|V^r(\seq{W_{M,N}(i)};[0;2^N))\|_{L_r}
\lesssim_r 2^{-\theta(N-M)/r}
 \left(
 \tau^{1-p/r}d_M^{1/r}
 +\tau^{1-p}d_M
 \right).
 \label{eq:W-bound}
\end{align}
where
\[
 d_M
 :=
 \EE\left(
 \|X_1\|^p\1_{\{a_{M-1}<\|X_1\|\leq a_M\}}
 \right).
\]
\end{lemma}
\begin{proof}
Fix $i \in [0;2^N)$ and take $0 \le b < 2^{N-M}$ such that $i \in[b2^{M};(b+1)2^{M})$, thus, $i_M= b2^M$ and 
\[
 W_{M,N}(i)
 :=
 S_{i,M}-S_{i,M-1}
 -S_{ b2^M,M}+S_{ b2^M,M-1} = \sum_{j=b2^M+1}^i Z_{j,M} -Z_{j,M-1},
\]
noting that $W_{M,N}(b2^M)=0$ and so Lemma~\ref{lem:zero-gluing} implies
\[
  V^r(\seq{W_{M,N}(i)};[0;2^N))^r
 \lesssim_r \sum_{b<2^{N-M}} V^r(\seq{W_{M,N}(i)};[b2^{M};(b+1)2^{M}))^r.
\]

Now, for $b2^M\le n_1<\dots<n_s<(b+1)2^M$ we have 
\[
\sum_{j=1}^{s-1} \|W_{M,N}(n_j)-W_{M,N}(n_{j+1})\|\le \sum_{j=1}^{s-1} \sum_{\ell=n_j+1}^{n_{j+1}} \|Z_{\ell,M} -Z_{\ell,M-1}\| \le \sum_{j=b2^M+1}^{(b+1)2^M} \|Z_{j,M} -Z_{j,M-1}\|
.\]

Therefore, 
\begin{align*}
 V^r(\seq{W_{M,N}(i)};[b2^{M};(b+1)2^{M}))
 &\leq V^1(\seq{W_{M,N}(i)};[b2^{M};(b+1)2^{M}))
 \\
 &\leq\sum_{j=b2^M+1}^{(b+1)2^M} \|Z_{j,M} -Z_{j,M-1}\|.
\end{align*}
 Define $L_{i,M}
 :=X_i\1_{\{a_{M-1}<\|X_i\|\leq a_M\}}$. Then $Z_{i,M}-Z_{i,M-1}=L_{i,M}-\EE( L_{i,M})$. Now, let $K_b$ be defined via,
\[
K_b:= \sum_{i=b2^M+1}^{(b+1)2^M}\1_{\{a_{M-1}<\|X_i\|\leq a_M\}}=\sum_{i=b2^M+1}^{(b+1)2^M}\1_{\{L_{i,M}\neq 0\}},
\]
that is, $K_b$ counts $i \in(b2^M;(b+1)2^M]$ with $L_{i,M}\neq 0$. Thus, we have 
\begin{align*}
 \sum_{j=b2^M+1}^{(b+1)2^M} \|Z_{j,M} -Z_{j,M-1}\|
 &\leq\sum_{j=b2^M+1}^{(b+1)2^M} \|L_{j,M}\| + \sum_{j=b2^M+1}^{(b+1)2^M} \|\EE(L_{j,M})\| 
 \\
 &\le a_MK_b+ 2^Ma_M\PP(a_{M-1}<\|X_1\|\leq a_M).
\end{align*}
To get the final inequality, to bound the first term, we use the fact that $\|L_{j,M}\|\le a_M\1_{\{a_{M-1}<\|X_j\|\leq a_M\}}$. For the second term, we use that $\|\EE(L_{j,M})\| \le \EE(a_M\1_{\{a_{M-1}<\|X_j\|\leq a_M\}}) = a_M\PP(a_{M-1}<\|X_1\|\leq a_M)$. Now, set $P_M:= \PP(a_{M-1}<\|X_1\|\leq a_M)$ and $\lambda_M:=2^MP_M$. Thus, the above implies 
\[
V^r(\seq{W_{M,N}(i)};[b2^{M};(b+1)2^{M})) \le a_M(K_b +\lambda_M).
\]
We claim that
\begin{equation}\label{eq:K-moment}
 \EE((K_b+\lambda_M)^r)
 \lesssim_r \lambda_M+\lambda_M^r.
\end{equation}
First observe, letting $I:= [b2^M+1;(b+1)2^M]$, gives
\begin{align*}
 \EE(K_b^2)
 &=\sum_{i\in I}\EE(\1_{\{L_{i,M}\neq0\}})
 +2\sum_{i<j,\ i,j\in I}
 \EE\bigl(\1_{\{L_{i,M}\neq0\}}
          \1_{\{L_{j,M}\neq0\}}\bigr)
 \\
 &=2^MP_M+2\binom{2^M}{2}P_M^2
 \\
 &\leq\lambda_M+\lambda_M^2
\end{align*}
where we use the pairwise independence of $\seq{X_n}$ to obtain the second equality. Furthermore, we have $\EE[(K_b+\lambda_M)^r] \lesssim_r \EE(K_b^r+\lambda_M^r)$. 

We now consider two cases. First assume $\lambda_M\leq1$. Then, $\lambda_M^2 \le \lambda_M$. Furthermore, $K_b^r\leq K_b^2$, because $K_b$ is a
nonnegative integer and $r\leq2$. Thus,
\[
\EE((K_b+\lambda_M)^r) \lesssim_r \EE(K_b^r+\lambda_M^r)\le\EE(K_b^2 )+\lambda_M^r\leq \lambda_M+\lambda_M^2+\lambda_M^r
 \lesssim_r \lambda_M + \lambda_M^r.
\]
This proves \eqref{eq:K-moment} in this case. Now, if $\lambda_M>1$, then $\lambda_M \le \lambda_M^2$ and Jensen's inequality gives
\begin{align*}
 \EE[(K_b+\lambda_M)^r]
 \leq
 \left(\EE((K_b+\lambda_M)^2)\right)^{r/2}
\lesssim_r  \left(\EE(K_b^2)+\lambda_M^2\right)^{r/2}
 \lesssim_r \lambda_M^r \lesssim_r \lambda_M + \lambda_M^r.
\end{align*}
Thus \eqref{eq:K-moment} holds in both cases. So, we have 
\[
\EE[(V^r(W_{M,N}(i);[b2^{M};(b+1)2^{M})))^r] \lesssim_r  a_M^r(\lambda_M+\lambda_M^r)
\]
and 
\[
  \EE[V^r(W_{M,N}(i);[0;2^N))^r]
 \lesssim_r  2^{N-M}a_M^r(\lambda_M+\lambda_M^r).
\]
Now we have 
\[
\tau^p2^{M-1}\1_{\{a_{M-1}<\|X_1\|\leq a_M\}}= a_{M-1}^p\1_{\{a_{M-1}<\|X_1\|\leq a_M\}}\le \|X_1\|^p\1_{\{a_{M-1}<\|X_1\|\leq a_M\}}
\]\
and taking expectations yields
\[
\frac{\tau^p}{2}\lambda_M \le d_M.
\]
Moreover,
\begin{align*}
 2^{-Nr/p}a_M^r2^{N-M}
=2^{-Nr/p}\tau^r2^{Mr/p}2^{N-M}
 =\tau^r2^{-\theta(N-M)}.
\end{align*}
Thus, we obtain
\begin{align*}
2^{-Nr/p}\EE[V^r(W_{M,N}(i);[0;2^N))^r] &\lesssim_r \tau^r2^{-\theta(N-M)}(\lambda_M+\lambda_M^r)\\
&\lesssim_r  2^{-\theta(N-M)}(\tau^{r-p}d_M + \tau^{(1-p)r}d_M^r) 
\end{align*}
Taking $r$-th roots and using
$(a+b)^{1/r}\leq a^{1/r}+b^{1/r}$ proves \eqref{eq:W-bound}.
\end{proof}
We now combine Lemmas \ref{lem:U} and \ref{lem:W} to obtain a bound on $\mathcal{Q}_\tau$. For this we shall make use of the convolution of sequences. For two sequences of real numbers $\seq{a_N}$ and $\seq{b_N}$, their convolution $(a*b)_N$ is defined by
\[
 (a*b)_N:=\sum_{M=0}^{N}a_{N-M}b_M
         =\sum_{M=0}^{N}a_Mb_{N-M}.
\]
For $1\leq r<\infty$, write
\[
 \|b_n\|_{\ell^r}:=\left(\sum_{N=0}^{\infty}|b_N|^r\right)^{1/r}.
\]
In the following, we shall make use of Young's inequality, which states that if $\seq{a_n}\in\ell^1$ and $\seq{b_n}\in\ell^r$, then
\begin{equation*}
\|a*b\|_{\ell^r}\leq\|a\|_{\ell^1}\|b\|_{\ell^r}.
\end{equation*}

\begin{proposition}\label{prop:truncated-budget}
Suppose $\seq{X_n}$ are pairwise independent and condition \eqref{eq:U:type:p} holds. Then 
\begin{equation}\label{eq:truncated-budget}
 \EE(\mathcal{Q}^r_\tau)\lesssim_ {p,r,\BB}
 \tau^{r-p}\EE(\|X_1\|^p)
 +\tau^{r(1-p)}\EE(\|X_1\|^p)^r.
\end{equation}
\end{proposition}
\begin{proof}
Set $k_j:=2^{-\theta j/r}$, as $\theta>0$, we have,
\[
 \|k_n\|_{\ell^1}
 =\sum_{j=0}^\infty2^{-\theta j/r}
 =\frac1{1-2^{-\theta/r}}
 <\infty.
\]
By  \eqref{eq:bass-identity} and Lemma~\ref{lem:subadditivity},
\begin{align*}
2^{-N/p}\norm{V^r(\seq{S_{n,N}};[0;2^N))}_{L_r}&\leq
\sum_{M=0}^{N-1}2^{-N/p}\|V^r(U_{M,N}(n);[0;2^N))\|_{L_r}\\
 &\qquad+\sum_{M=1}^{N}2^{-N/p}\|V^r(W_{M,N}(n);[0;2^N))\|_{L_r}\\
 &\lesssim_r \sum_{M=0}^{N}k_{N-M}h_M^{1/r} + \sum_{M=0}^{N}k_{N-M}
 \left(
 \tau^{1-p/r}d_M^{1/r}
 +\tau^{1-p}d_M
 \right)\\
 &\lesssim_r(k*h^{1/r})_N
 +\tau^{1-p/r}(k*d^{1/r})_N
 +\tau^{1-p}(k*d)_N.
\end{align*}
Thus, by Minkowski's inequality and Young's inequality in $\ell^r$, we have
\begin{align*}
    \EE(\mathcal{Q}_\tau^r)
 &=\sum_{N=0}^\infty 2^{-rN/p}\norm{V^r(\seq{S_{n,N}};[0;2^N))}_{L_r}^r= \norm{2^{-N/p}\norm{V^r(\seq{S_{n,N}};[0;2^N))}_{L_r}}_{\ell^r}^r\\
 &\lesssim_r (\|(k*h^{1/r})_N\|_{\ell^r}
 +\tau^{1-p/r}\|(k*d^{1/r})_N\|_{\ell^r}
 +\tau^{1-p}\|(k*d)_N\|_{\ell^r})^r\\
 &\lesssim_r\|k\|_{\ell^1}^r(\|h_N^{1/r}\|_{\ell^r}
 +\tau^{1-p/r}\|d_N^{1/r}\|_{\ell^r}
 +\tau^{1-p}\|d_N\|_{\ell^r})^r
\end{align*}
Now
\[
 \|h_N^{1/r}\|_{\ell^r}^r
 =\sum_{N=0}^\infty h_N
 \lesssim_{p,r}\tau^{r-p}\EE(\|X_1\|^p)
\]
by \eqref{eq:h-sum}. Furthermore\footnote{We set $d_0=0$.},
\[
 \|d^{1/r}_N\|_{\ell^r}^r
 =\sum_{N=0}^\infty d_N =\sum_{N=1}^\infty \EE\left(
 \|X_1\|^p\1_{\{a_{N-1}<\|X_1\|\leq a_N\}}
 \right)
 \leq \EE(\|X_1\|^p).
\]
Finally,
\[
 \|d_N\|_{\ell^r}^r
 =\sum_{N=0}^\infty d_N^r
 \leq\left(\sum_{N=0}^\infty d_N\right)^r
 \leq \EE(\|X_1\|^p)^r.
\]
Then \eqref{eq:truncated-budget} follows from the inequality $(a+b+c)^r\leq3^{r-1}(a^r+b^r+c^r)$.
\end{proof}
We can easily bound $\mathcal{R}_\tau$ in the case $p>1$.
\begin{proposition}
\label{prop:R:E}
For $p>1$, we have
\begin{equation}\label{eq:R-expectation}
 \EE(\mathcal{R}_\tau)
 \lesssim_p \tau^{1-p}\EE(\|X_1\|^p).
\end{equation}
\end{proposition}
\begin{proof}
    Since
\[
 \EE(\|Y_{i,N+1}\|)
 \leq2\EE\left(
 \|X_1\|\1_{\{\|X_1\|>\tau2^{(N+1)/p}\}}
 \right),
\]
we have
\[
\EE(\mathcal{R}_\tau)
 \lesssim
 \sum_{N=0}^\infty
 2^{N(1-1/p)}
 \EE\left(
 \|X_1\|\1_{\{\|X_1\|>\tau2^{(N+1)/p}\}}
 \right).
\]
We have
\begin{align*}
    \sum_{N=0}^\infty
 2^{N(1-1/p)}
 \EE\left(
 \|X_1\|\1_{\{\|X_1\|>\tau2^{(N+1)/p}\}}
 \right)
 &=\EE\left(\sum_{N=0}^\infty2^{N(1-1/p)}
 \|X_1\|\1_{\{\|X_1\|>\tau2^{(N+1)/p}\}}
 \right)\\
 &=\EE\left(\|X_1\|\sum_{\{N:\|X_1\|>\tau2^{(N+1)/p}\}}2^{N(1-1/p)}\right).
\end{align*}
For $\|X_1\| \le \tau2^{1/p}$ the inner sum is empty.  For $\|X_1\|>\tau2^{1/p}$, let $M\ge0$ be the largest
integer with $\|X_1\|>\tau2^{(M+1)/p}$ and so $\|X_1\|^{p-1}>\tau^{p-1}2^{(p-1)/p}2^{M(p-1)/p}$ 
\begin{align*}
    \|X_1\|\sum_{\{N:\|X_1\|>\tau2^{(N+1)/p}\}}2^{N(1-1/p)} = \|X_1\|\sum_{N=0}^{M}2^{N(1-1/p)} &=\|X_1\|2^{M(1-1/p)}\sum_{N=0}^{M}(2^{1-1/p})^{-N}\\ 
    &\lesssim_p  \|X_1\|2^{M(1-1/p)}
      \lesssim_p \frac{\|X_1\|^p}{\tau^{p-1}}.
\end{align*}
 Taking expected values yields the result.
\end{proof}
\begin{proposition}
\label{prop:tech}
 Suppose $\seq{X_n}$ are pairwise independent and satisfy \eqref{eq:U:type:p}. Then, for every $t>0$,
\[
 \PP\left(V^r\left(\left\{\frac{S_n}{n^{1/p}}\right\}\right)\ge t\right)
 \lesssim_{p,r,\BB} \frac{\EE(\|X_1\|^p)}{t^p}.
\]
\end{proposition}
\begin{proof}
For the case $p>1$, Proposition~\ref{prop:truncated-budget}, 
\eqref{eq:R-expectation} (with $\tau=t$) and Markov's inequality yield
\begin{align*}
 \PP(\mathcal{Q}_t\ge t)
 &\lesssim_{r,p,\BB}
 \frac{\EE(\|X_1\|^p)}{t^p}
 +\left(\frac{\EE(\|X_1\|^p)}{t^p}\right)^r,
 \\
 \PP(\mathcal{R}_t\ge t)
 &\lesssim_p \frac{\EE(\|X_1\|^p)}{t^p}.
\end{align*}
and the result follows from Proposition \ref{prop:QR:decomp}, \eqref{eq:global-p>1}. 

For the case $p=1$, define
\[
 \mathcal G_\tau
 :=
 \bigcap_{N=0}^\infty
 \left\{
 \max_{1\leq i\leq2^{N+1}}\|X_i\|
 \leq\tau2^{N+1}
 \right\}.
\]
Thus, we have  
\[
 \PP(\mathcal G_\tau^c)
 \leq
 \sum_{N=0}^\infty
 2^{N+1}\PP(\|X_1\|>\tau2^{N+1})
\le \frac{2\EE(\|X_1\|)}{\tau}.
\]
Now, set
\[
 m_N:=\EE\left(X_1\1_{\{\|X_1\|>\tau 2^N\}}\right).
\]
On the event $\mathcal G_{\tau}$, for $1\leq i\leq 2^{N+1}$, we have
\[
 Y_{i,N+1}
 =-\EE\left(X_i\1_{\{\|X_i\|>\tau 2^{N+1}\}}\right)
 =-m_{N+1},
\]
Thus, for
$2^N\leq n<2^{N+1}$, we have $R_{n,N+1}=-n m_{N+1}$ and hence
\[
 B_n=\frac{S_{n,N+1}}{n}-m_{N+1}.
\]
As in the proof of Proposition~\ref{prop:QR:decomp}, set
$D_n:=B_{2^N}$ and $E_n:=B_n-D_n$ for $2^N\leq n<2^{N+1}$.
Then, on $\mathcal G_{\tau}$,
\[
 E_n=\frac{S_{n,N+1}}{n}-\frac{S_{2^N,N+1}}{2^N},
\mbox{ and }
 D_n=\frac{S_{2^N,N+1}}{2^N}-m_{N+1}.
\]
Since the term subtracted in $E_n$ is constant on $[2^N;2^{N+1})$,
Lemma~\ref{lem:weight} gives
\begin{align*}
 V^r(\seq{E_n};[2^N;2^{N+1}))
 &=V^r\left(\left\{\frac{S_{n,N+1}}{n}\right\};[2^N;2^{N+1})\right)\\
 &\leq 2\cdot 2^{-N}V^r(\seq{S_{n,N+1}};[0;2^{N+1}))
 =4T_{N+1}(\tau).
\end{align*}
Since $E_{2^N}=0$ for every $N$, Lemma~\ref{lem:zero-gluing} yields
\[
 V^r(\seq{E_n})
 \lesssim_r
 \left(\sum_{N=0}^{\infty}T_{N+1}(\tau)^r\right)^{1/r}
 \leq \mathcal{Q}_{\tau}.
\]

For $D_n$, note first that, since $S_{0,N+1}=0$,
\[
 \frac{\|S_{2^N,N+1}\|}{2^N}
 \leq 2^{-N}V^r(\seq{S_{n,N+1}};[0;2^{N+1}))
 =2T_{N+1}(\tau).
\]
Furthermore, since $V^r\leq V^1$ and each difference of two tail means
telescopes over consecutive indices, we have
\begin{align*}
 V^r(\{m_{N}\})
 &\leq \sum_{N=1}^{\infty}\|m_N-m_{N+1}\|\\
 &=\sum_{N=1}^{\infty}
 \left\|\EE\left(X_1\1_{\{\tau 2^N<\|X_1\|\leq \tau 2^{N+1}\}}\right)\right\|\\
 &\leq \sum_{N=1}^{\infty}
 \EE\left(\|X_1\|\1_{\{\tau 2^N<\|X_1\|\leq \tau 2^{N+1}\}}\right)
 \leq \EE(\|X_1\|),
\end{align*}
Since $D_n$ is constant on each $[2^N;2^{N+1})$,
Lemmas~\ref{lem:subadditivity} and~\ref{lem:ellr-control} now give
\begin{align*}
 V^r(\seq{D_n})
 &=V^r(\{B_{2^{N-1}}\})\\
 &\leq 2\left(\sum_{N=0}^{\infty}
             \left\|\frac{S_{2^N,N+1}}{2^N}\right\|^r\right)^{1/r}
       +V^r(\{m_{N}\})\\
 &\leq 4\mathcal{Q}_{\tau}+\EE(\|X_1\|).
\end{align*}
Thus, on $\mathcal G_{\tau}$, we have
\[
 V^r(\seq{B_n})
 \leq V^r(\seq{E_n})+V^r(\seq{D_n})
 \lesssim_r \mathcal{Q}_{\tau}+\EE(\|X_1\|).
\]

Now, for $t>0$, take $\tau=t$. Applying Markov's inequality on
$\mathcal G_t$ gives
\begin{align*}
 \PP\left(V^r(\seq{B_n})\geq t\right)
 &\leq \PP(\mathcal G_t^c)
       +\frac{1}{t^r}\EE\left(\1_{\mathcal G_t}V^r(\seq{B_n})^r\right)\\
 &\lesssim_r \frac{\EE(\|X_1\|)}{t}
       +\frac{\EE(\mathcal{Q}_t^r)+\bigl(\EE(\|X_1\|)\bigr)^r}{t^r}\\
 &\lesssim_{r,\BB} \frac{\EE(\|X_1\|)}{t}
       +\left(\frac{\EE(\|X_1\|)}{t}\right)^r,
\end{align*}
where we use Proposition~\ref{prop:truncated-budget} with $p=1$ to
obtain the final inequality and the result follows.
\end{proof}
We are now ready to prove the results we discussed in the introduction.
\subsection{Proof of Theorem \ref{thrm:gen:deacosta}}
\label{subsec:proof:deacosta}
For  $(i)\implies (ii)$, let $1\le p<r\le 2$ (it suffices to consider the case $r\le 2$ by Lemma \ref{lem:monotone-r}) and a sequence $\seq{X_n}$ of centred, i.i.d.\ $L_p(\BB)$ random variables be given. As $\BB$ is of stable type $p$, we may take $q>p$ such that $\BB$ is of type $q$. Now set $s:= \min(r,q) \le q$ and so $\BB$ is of type $s$. Proposition \ref{prop:tech} then implies 
\[
 \PP\left(V^s\left(\left\{\frac{S_n}{n^{1/p}}\right\}\right)\ge t\right)
 \lesssim_{p,s,\BB} \frac{\EE(\|X_1\|^p)}{t^p}.
\]
Indeed $\seq{X_n}$ are independent and condition \eqref{eq:U:type:p} is satisfied (with $s$ instead of $r$) as $\BB$ is of type $s$. Condition $(ii)$ of Theorem \ref{thrm:gen:deacosta} then follows from Lemma \ref{lem:monotone-r}, as $s\le r$.

$(ii)\implies (iii)$ follows by the continuity of the probability measure.

For $(iii)\implies (i)$, for a sequence in $\BB$,  $\seq{z_n}$, write
\[
    B_n(\seq{z_n}):=\frac{1}{n^{1/p}}\sum_{i=1}^{n}z_i,
    \mbox{ and }
    D_m(\seq{z_n}):=
    \left(
        \sum_{j=1}^{m}
        \bigl\|B_{2^{j}}(\seq{z_n})-B_{2^{j-1}}(\seq{z_n})\bigr\|^2
    \right)^{1/2}.
\]
Moreover, taking the partition $1,2,4,\ldots,2^m$ in the definition
of $V^2$ gives
\[
    D_m(\seq{z_n})\leq V^2\bigl(\seq{B_n(\seq{z_n})}\bigr).
\]

Suppose that $\BB$ is not of stable type $p$. Then
\cite[Theorem 9.6]{ledoux2013probability} implies that $\BB$ contains
the spaces $\ell_p^n$ uniformly. That is, for each $n$ we can find
$v_1,\ldots,v_n \in \BB$ such that for all $a_1,\ldots,a_n \in \RR$
we have
\begin{equation}\label{eq:vmz-uniform-lp}
    \left(\sum_{i=1}^n |a_i|^p\right)^{1/p}
    \leq
    \left\|\sum_{i=1}^n a_i v_i\right\|
    \leq
    2\left(\sum_{i=1}^n |a_i|^p\right)^{1/p}.
\end{equation}
Now, fix $k\geq 1$, set $m_k:=k^6$, $N_k:=2^{m_k}$ and
$n_k:=N_k^2$, and choose $v^{(k)}_1,\ldots,v^{(k)}_{n_k}$ as in
\eqref{eq:vmz-uniform-lp} (with $n=n_k$).

Let $\seq{J^{(k)}_n}$ be i.i.d.\ uniform on $\{1,\ldots,n_k\}$, and
let $\seq{\varepsilon_n^{(k)}}$ be a Rademacher sequence independent
of $\seq{J^{(k)}_n}$. Set
\[
    Y_i^{(k)}:=\varepsilon_i^{(k)}v^{(k)}_{J^{(k)}_i}.
\]
Then, for each $k\geq 1$, the $\seq{Y^{(k)}_n}$ are symmetric
i.i.d.\ random variables with $\|Y_i^{(k)}\|\leq 2$. Let $E_k$ be
the event that $J_1^{(k)},\ldots,J_{N_k}^{(k)}$ are all distinct.
For $i\neq j$, independence gives
\[
    \mathbb P(J^{(k)}_i=J^{(k)}_j)
    =\sum_{\ell=1}^{n_k}
    \mathbb P(J^{(k)}_i=\ell)\mathbb P(J^{(k)}_j=\ell)
    =\frac{1}{n_k}.
\]
Hence,
\[
    \mathbb P(E_k^c)
    \leq \binom{N_k}{2}\frac{1}{n_k}
    =\frac{N_k-1}{2N_k}<\frac{1}{2}.
\]

For $1\leq j\leq m_k$, we have
\[
\begin{aligned}
    &B_{2^j}(\seq{Y^{(k)}_n})-B_{2^{j-1}}(\seq{Y^{(k)}_n})\\
    &\quad=
    \left(\frac{1}{2^{j/p}}-\frac{1}{2^{(j-1)/p}}\right)
    \sum_{i=1}^{2^{j-1}}\varepsilon_i^{(k)}v^{(k)}_{J^{(k)}_i}
    +\frac{1}{2^{j/p}}
    \sum_{i=2^{j-1}+1}^{2^j}\varepsilon_i^{(k)}v^{(k)}_{J^{(k)}_i}.
\end{aligned}
\]
On the event $E_k$, since $2^j\leq 2^{m_k}=N_k$, the indices
$J_1^{(k)},\ldots,J_{2^j}^{(k)}$ are distinct. Applying the lower
bound in \eqref{eq:vmz-uniform-lp} gives
\begin{align*}
    &\|B_{2^j}(\seq{Y^{(k)}_n})-B_{2^{j-1}}(\seq{Y^{(k)}_n})\|^p\\
    &\quad\geq
    \sum_{i=1}^{2^{j-1}}
    \left|\left(\frac{1}{2^{j/p}}-\frac{1}{2^{(j-1)/p}}\right)
    \varepsilon_i^{(k)}\right|^p
    +\sum_{i=2^{j-1}+1}^{2^j}
    \left|\frac{\varepsilon_i^{(k)}}{2^{j/p}}\right|^p\\
    &\quad\geq
    \sum_{i=2^{j-1}+1}^{2^j}
    \left|\frac{\varepsilon_i^{(k)}}{2^{j/p}}\right|^p
    =\frac{1}{2}.
\end{align*}
Therefore, using the fact that $\sqrt{m_k}=k^3$, we obtain
\begin{equation}\label{eq:vmz-dyadic-lower}
    \mathbb P\bigl(D_{m_k}(\seq{Y^{(k)}_n})\geq 2^{-1/p}k^3\bigr)
    \geq \mathbb P(E_k)>\frac{1}{2}.
\end{equation}
We may take all the random variables $J_i^{(k)}$ and
$\varepsilon_i^{(k)}$, for $i,k\geq 1$, to be mutually independent.
Now, set
\[
    X_i:=\sum_{k=1}^{\infty}\frac{Y_i^{(k)}}{k^2}.
\]
The series converges absolutely in $\BB$, since
$\|Y_i^{(k)}\|\leq 2$ for all $i,k$. For each $i\geq 1$, $X_i$
depends only on the random variables $J_i^{(k)}$ and
$\varepsilon_i^{(k)}$ with $k\geq 1$. These families are independent
for distinct $i$, so the $X_i$ are independent. Moreover, for each
$k$, the distribution of $Y_i^{(k)}$ is the same for every $i$. By independence
over $k$, the joint distribution of $\seq{Y_i^{(k)}}_{k\geq 1}$ is therefore the
same for every $i$, and hence the $X_i$ are identically distributed.
Since $\mathbb E(Y_i^{(k)})=0$ for every $k$ and
$\sum_{k=1}^{\infty}2/k^2<\infty$, we have $\mathbb E(X_i)=0$ and $X_i\in L_p(\BB)$.

Now, fix $k\geq 1$. We define a new random variable which will be $X_i$, but we flip the $kth$ term in the sum. That is, we set
\[
    \widetilde X_i^{(k)}
    :=\sum_{\substack{\ell\geq 1\\ \ell\neq k}}
      \frac{Y_i^{(\ell)}}{\ell^2}-\frac{Y_i^{(k)}}{k^2}
    =X_i-\frac{2}{k^2}Y_i^{(k)}.
\]
 One has that $\seq{\widetilde X_n^{(k)}}$ have the same joint distribution as $\seq{X_n}$. The triangle inequality yields
\[
    \frac{2}{k^2}D_{m_k}(\seq{Y^{(k)}_n})
    =D_{m_k}(\seq{X_n-\widetilde X_n^{(k)}})
    \leq D_{m_k}(\seq{X_n})+D_{m_k}(\seq{\widetilde X_n^{(k)}}).
\]
Thus, whenever $D_{m_k}(\seq{Y_n^{(k)}})\geq 2^{-1/p}k^3$, at least
one of the two terms on the right is at least $2^{-1/p}k$. Equality
in distribution yields
\[
    \frac{1}{2}
    \leq \mathbb P\bigl(D_{m_k}(\seq{Y^{(k)}_n})\geq 2^{-1/p}k^3\bigr)
    \leq 2\mathbb P\bigl(D_{m_k}(\seq{X_n})\geq 2^{-1/p}k\bigr).
\]
Thus, for every $k\geq 1$,
\[
    \mathbb P\!\left(
        V^2\bigl(\seq{B_n(\seq{X_n})}\bigr)\geq 2^{-1/p}k
    \right)\geq\frac{1}{4}.
\]
Letting $k\to\infty$ and using continuity of the probability measure
from above yields
\[
    \mathbb P\!\left(
        V^2\bigl(\seq{B_n(\seq{X_n})}\bigr)=\infty
    \right)\geq\frac{1}{4}.
\]
This contradicts statement $(iii)$ with $r=2$. Therefore $\BB$ is of stable type $p$.

\subsection{Proofs of Theorems \ref{thrm:main:banach} and \ref{thrm:quant:main:banach}}
The proof of Theorem \ref{thrm:quant:main:banach} is exactly analogous to the proof of the implication $(i) \implies (ii)$ of Theorem \ref{thrm:gen:deacosta} (cf.\ Section
\ref{subsec:proof:deacosta}. We take $q>p$ such that $\BB$ is of pairwise type $q$ and set $s:= \min(r,q) \le q$ and so $\BB$ is of pairwise type $s$ by Theorem \ref{rem:ex:pairwise}$(i)$. The result then follows from Proposition \ref{prop:tech} as 
$\seq{X_n}$ are pairwise i.i.d.\ and condition \eqref{eq:U:type:p} is satisfied (with $s$ instead of $r$) as $\BB$ is of pairwise type $s$. Furthermore, Theorem \ref{thrm:quant:main:banach} gives the first implication in Theorem \ref{thrm:main:banach}.

For the second implication, let $\seq{X_n}$ be a
sequence of pairwise i.i.d.\ $L_p(\BB)$ random variables with
$\mathbb{E}(X_1)=0$, and set $S_n:=\sum_{i=1}^n X_i$. If $\BB$ is of pairwise VMZ type $p<2$ then $S_n/n^{1/p}$ has finite $2$-variation and is therefore Cauchy. Hence, there exists a $\BB$-valued random variable $Z$ such that
\[
    \frac{S_n}{n^{1/p}}\to Z 
\]
almost surely. For $f\in\BB^*$, we have $\seq{f(X_n)}$ are pairwise
i.i.d., $L_p$ real-valued random variables, and satisfy $\mathbb{E}(f(X_1))=0$.
Thus, by continuity of $f$ and the real-valued pairwise Marcinkiewicz--Zygmund strong law, we have
\[
    f(Z)
    =\lim_{n\to\infty}\frac{1}{n^{1/p}}\sum_{i=1}^n f(X_i)
    =0
\]
almost surely. Thus, for every $f\in\BB^*$, $f(Z)=0$ almost surely. Since the law of a random
variable in a separable Banach space is determined by the distributions of its images under the dual space elements \cite[Section~2.1, p.\ 33]{ledoux2013probability}, we must have $Z=0$ almost surely.

Now, for the final implication, suppose $\BB$ is of pairwise MZ type $p$. For all centred, pairwise i.i.d.\ sequences of random variables $\seq{X_n}$ in \(L_p(\BB)\), if we write 
\[  H(\seq{X_n}):=\sup_{n\geq1}\frac{\left\|\sum_{i=1}^nX_i\right\|}{n^{1/p}}
\]
then $H(\seq{X_n})<\infty$ almost surely as $n^{-1/p}\sum_{i=1}^nX_i\to 0$ almost surely.

The rest of the proof now follows in three steps.
\medskip

\noindent\emph{Step 1. A uniform bound on $H$ with high probability.}
We claim that there exists $C\geq1$, that depends only on $\BB$ and $p$, such that, for all centred, pairwise i.i.d.\ sequences of random variables $\seq{X_n}$ in \(L_p(\BB)\) with $\EE(\|X_1\|^p)\leq1$, we have 
\begin{equation*}
\PP(H(\seq{X_n})>C)\leq\frac{1}{2}.
\end{equation*}
Suppose not. Then for each $j\geq1$, take a sequence
$\seq{X_n^{(j)}}$ of centred, pairwise i.i.d.\ $L_p(\BB)$ random variables with $\EE(\|X_1^{(j)}\|^p)\leq1$ and
\begin{equation*}
\PP(H(\seq{X_n^{(j)}})>2^{2j})>\frac{1}{2}.
\end{equation*}
Take independent copies of the entire sequences so that the
$\sigma$-algebras $\sigma(X_n^{(j)}:n\geq 1)$ are independent as $j$ varies. For a fixed sequence of  $e=\seq{e_n}$ with values in \{1,-1\}, set
\[
    Z_i^e:=\sum_{j=1}^\infty 2^{-j}e_jX_i^{(j)}.
\]
For each \(i,j\), identical distribution gives
\(\|X_i^{(j)}\|_{L_p}=\|X_1^{(j)}\|_{L_p}\leq1\). Hence
\[
    \EE\left(\sum_{j=1}^{\infty}2^{-j}\|X_i^{(j)}\|\right)
    =\sum_{j=1}^{\infty}2^{-j}\EE(\|X_i^{(j)}\|)
    \leq 1.
\]
Thus, on an event of probability one, the series defining $Z_i^e$
converges absolutely.
It also converges in $L_p(\BB)$. Thus, $\|Z_i^e\|_{L_p}\leq1$ and
$\EE(Z_i^e)=0$.

For $u\neq v$, pairwise independence within each sequence and
independence of $\sigma(X_n^{(j)}:n\geq 1)$ as $j$ varies imply that 
$\sigma(X_u^{(j)}:j\geq1)$ and $\sigma(X_v^{(j)}:j\geq1)$ are
independent. Hence $Z_u^e$ and $Z_v^e$ are independent for each
fixed $e$. Furthermore, the
joint distribution of $\seq{X_i^{(n)}}$ is the same for every $i$, so the $\seq{Z_n^e}$ are identically distributed. Thus, $\seq{Z_n^e}$ are pairwise i.i.d. Therefore we have $H(\seq{Z_n^e})<\infty$ almost surely for every fixed $e$. Now,
for each sequence \(e\in\{-1,1\}^{\mathbb{N}}\), set
\[
g(e):=\PP(H(\seq{Z_n^e})=\infty).
\]
 The preceding argument gives $g(e)=0$, for every $e$. Now let $\varepsilon=\seq{\varepsilon_n}$ be a Rademacher sequence, independent of the entire family
$X_i^{(j)}$ for every ${i,j\geq1}$. Write $Z_i=Z_i^\varepsilon$ and
$\mathcal{G}=\sigma(\varepsilon_j:j\geq1)$. By independence, we have
\[
\PP(H(\seq{Z_n})=\infty\mid\mathcal G)
    =g(\varepsilon)=0
\]
almost surely. Taking expectations  gives
\[
   \PP(H(\seq{Z_n})=\infty)
    =0.
\]
Now, as in the proof of Theorem~\ref{thrm:gen:deacosta}, fix \(k\geq1\)
and reverse the sign of the \(k\)-th term, setting
\[
    \widetilde Z_i^{(k)}
    :=\sum_{\substack{\ell\geq1\\ \ell\neq k}}
        2^{-\ell}\varepsilon_\ell X_i^{(\ell)}
      -2^{-k}\varepsilon_kX_i^{(k)}
    =Z_i-2^{1-k}\varepsilon_kX_i^{(k)}.
\]
Doing this means that $\seq{\widetilde Z_n^{(k)}}$ has the same joint distribution as $\seq{Z_n}$. By the triangle inequality,
\[
    2^{1-k}H(\seq{X_n^{(k)}})
    =H(\seq{Z_n-\widetilde Z_n^{(k)}})
    \leq H(\seq{Z_n})+H(\seq{\widetilde Z_n^{(k)}})
\]
almost surely. On the event $\{H(\seq{X_n^{(k)}})>2^{2k}\}$, the
left-hand side is greater than $2^{k+1}$, so at least one of the two terms
on the right is greater than $2^k$. Thus,
\[
\frac{1}{2}
<\PP\bigl(H(\seq{X_n^{(k)}})>2^{2k}\bigr)
    \leq 2\PP\bigl(H(\seq{Z_n})>2^k\bigr).
\]
Since \(H(\seq{Z_n})<\infty\) almost surely, continuity of the measure yields
\[
    \lim_{k\to\infty}\PP\bigl(H(\seq{Z_n})>2^k\bigr)
    =\PP\bigl(H(\seq{Z_n})=\infty\bigr)=0,
\]
a contradiction.

\medskip
\noindent\emph{Step 2. Prove the type $p$ inequality for pairwise i.i.d.\ random variables.}
Let $Y_1,\ldots,Y_m$ be centred, pairwise i.i.d.\ random variables in $L_p(\BB)$. Set $M :=\EE(\|Y_1\|^p)^{1/p}$ and $X_i:= Y_i/M$ (if $M=0$, then the random variables are 0 and the type $p$ bound trivially holds). Thus, $\EE(\|X_1\|^p)=1$. For $k\ge 1$, take independent copies,
$(X_1^{(k)},\ldots,X_m^{(k)})$, of $(X_1,\ldots,X_m)$, and, for $1\leq i\leq m$, set
\[
    \widehat{X}_{(k-1)m+i}:=X_i^{(k)}.
\]
Thus $\seq{\widehat{X}_n}$ is a concatenation of $(X_1,\ldots,X_m)$ with two entries from the same tuple independent by pairwise independence and two entries
from different tuples are independent by construction. Furthermore $\seq{\widehat{X}_n}$ is identically distributed (they all have the same distribution as $X_i$). So, from step 1, we may take $C$ such that
\begin{equation*}
\PP(H(\seq{\widehat{X}_n})>C)\leq\frac{1}{2}.
\end{equation*}
Now, set $S_n=\sum_{i=1}^n\widehat{X}_i$, and
$W_k=S_{km}-S_{(k-1)m}$. So, $W_k$ is the sum of the tuple $(X_1^{(k)},\ldots,X_m^{(k)})$ and so the random variables $\seq{W_n}$ are independent. Furthermore, the random variables $\seq{W_n}$ have the same distribution as $W_1=\sum_{i=1}^mX_i$.

Now, on $\{H(\seq{\widehat{X}_n})\leq C\}$, for
every $k\geq1$ we have
\[
    \|W_k\|
    \leq \|S_{km}\|+\|S_{(k-1)m}\|
    \leq C((km)^{1/p}+((k-1)m)^{1/p})
    \leq 2C(km)^{1/p}.
\]
Let \(a=(2C)^pm\). Then, for each $L\geq1$, we have
\[
\begin{aligned}
    \tfrac12
    &\leq\PP(H(\seq{\widehat{X}_n})\leq C)
     \leq\PP\left(\bigcap_{k=1}^L\{\|W_k\|^p\leq ak\}\right)\\
    &=\prod_{k=1}^L\left(1-\PP(\|W_1\|^p>ak)\right)
     \leq\exp\left(-\sum_{k=1}^L\PP(\|W_1\|^p>ak)\right),
\end{aligned}
\]
where the equality follows from  the fact that $\seq{W_n}$ are i.i.d.\, and the last inequality follows from $1-x\leq e^{-x}$.
Taking logarithms and letting $L\to\infty$ yields
\[
\sum_{k=1}^\infty\PP(\|W_1\|^p>ak)\leq\log 2
\]
For $ t \in [0,a]$, we can  bound $\PP(\|W_1\|^p>t)$ by 1 and for 
$t \in [ak,a(k+1)]$ we can bound it by \(\PP(\|W_1\|^p>ak)\). Thus,
\[
    \EE(\|W_1\|^p)=\int_0^\infty\PP(\|W_1\|^p>t)\,dt
    \leq a+a\sum_{k=1}^\infty\PP(\|W_1\|^p>ak)
    \leq (2C)^p(1+\log 2)m.
\]
Thus,
\[
\EE\left(\left\|\sum_{i=1}^m Y_i\right\|^p\right) =M^p\EE\left(\left\|\sum_{i=1}^m X_i\right\|^p\right)=\EE(\|Y_1\|^p)\EE(\|W_1\|^p)
    \leq m(2C)^p(1+\log 2)\EE(\|Y_1\|^p)
\]

\medskip
\noindent\emph{Step 3. Removing the identical-distribution assumption.}
Let $Y_1,\ldots,Y_m$ be centred, pairwise independent random variables in $L_p(\BB)$. Assume \(m\geq2\). For a Borel set \(A\subseteq\BB\), set
\[
    \mu_j(A):=\PP(Y_j\in A),
    \mbox{ and }
    \mu(A):=\frac{1}{m}\sum_{j=1}^m\mu_j(A).
\]
Take $m+1$ independent copies,
$(Y_1^{(a)},\ldots,Y_m^{(a)})$ for $0\leq a\leq m$, of $(Y_1,\ldots,Y_m)$ . Independently of these
copies, take random variables $R,J$ that are uniform on $\{1,\ldots,m\}$ and a uniform
permutation $\pi$ of $\{1,\ldots,m\}$, with the random variables $R, J, \pi$ also independent. Now, define the event $D:=\{R<m\}$ which satisfies $\PP(D) = (m-1)/m$. Furthermore, $D$ will be independent of $\pi,J$ and of all the tuples $(Y_1^{(a)},\ldots,Y_m^{(a)})$, as $R$ is. Now, for $1\leq a\leq m$, set
\[
    U_a:=
    \begin{cases}
        Y_{\pi(a)}^{(0)},&\text{on }D,\\
        Y_J^{(a)},&\text{on }D^c.
    \end{cases}
\]
Fix $a$. There are $(m-1)!$ permutations with $\pi(a)=j$, so
$\PP(\pi(a)=j)=1/m$. Since $D$, $\pi$ and $(Y_1^{(0)},\ldots,Y_m^{(0)})$ are independent, we have 
\[
    \PP(U_a\in A\mid D)
    =\sum_{j=1}^m
      \frac{\PP(D\cap\{\pi(a)=j\}\cap\{Y_j^{(0)}\in A\})}{\PP(D)}
    =\frac1m\sum_{j=1}^m\mu_j(A)=\mu(A).
\]
where we use the fact that the events $\{\pi(a)=j\}$ are disjoint. 

Furthermore, as  $J$, $D^c$ and $(Y_1^{(a)},\ldots,Y_m^{(a)})$ are all independent, we likewise have
\[
    \PP(U_a\in A\mid D^c)
    =\sum_{j=1}^m
      \frac{\PP(D^c\cap\{J=j\}\cap\{Y_j^{(a)}\in A\})}{\PP(D^c)}=\mu(A).
\]
Thus,
\[
\PP(U_a\in A)= \PP(D)\PP(U_a\in A\mid D)+ \PP(D^c)\PP(U_a\in A\mid D^c) = \mu(A)
\]
and so, $U_a$ has distribution $\mu$ for every $a$. In particular,
\begin{equation*}
    \EE(U_a)=\frac{1}{m}\sum_{j=1}^m\EE(Y_j)=0,
    \mbox{ and }  m\EE(\|U_a\|^p)=\sum_{j=1}^m\EE(\|Y_j\|^p).
\end{equation*}
We now show that $U_1,\ldots, U_m$ are pairwise independent. Take $a\ne b$ and Borel sets
$A,B\subseteq\BB$. For $i\ne j$, exactly $(m-2)!$ permutations
satisfy $\pi(a)=i,\ \pi(b)=j$. Hence, $\PP(\{\pi(a)=i, \pi(b)=j\})=1/(m(m-1))$. So, independence yields, 
\begin{align*}
     \PP(U_a\in A,U_b\in B\mid D)
    &=\sum_{i\neq j}
      \frac{\PP(D\cap\{\pi(a)=i, \pi(b)=j\}\cap\{Y_i^{(0)}\in A,Y_j^{(0)}\in B\})}{\PP(D)}\\
      &=
    \frac{1}{m(m-1)}\sum_{i\ne j}\mu_i(A)\mu_j(B).
\end{align*}
Similarly, we have
\begin{align*}
     \PP(U_a\in A,U_b\in B\mid D^c)
    &=\sum_{j=1}^m
      \frac{\PP(D^c\cap\{J=j\}\cap\{Y_j^{(a)}\in A,Y_j^{(b)}\in B\})}{\PP(D^c)}\\
      &=
    \frac{1}{m}\sum_{j=1}^m\mu_j(A)\mu_j(B).
\end{align*}
By the law of total probability,
\[
\begin{aligned}
    \PP(U_a\in A,U_b\in B)
    &=\PP(D)\PP(U_a\in A,U_b\in B\mid D)+\PP(D^c)\PP(U_a\in A,U_b\in B\mid D^c)\\
    &=\frac{m-1}{m}\frac{1}{m(m-1)}
        \sum_{i\ne j}\mu_i(A)\mu_j(B)
      +\frac1m\frac1m\sum_{j=1}^m\mu_j(A)\mu_j(B)\\
    &=\frac{1}{m^2}\sum_{i,j=1}^m\mu_i(A)\mu_j(B)
      =\mu(A)\mu(B).
\end{aligned}
\]
This proves pairwise independence. Thus, Step 2 implies 
\[
\EE\left(\left\|\sum_{a=1}^mU_a\right\|^p\right)
     \leq (2C)^p(1+\log 2)m\EE(\|U_1\|^p)
\]

Finally, on the event  $D$, the sum $\sum_{a=1}^mU_a$ is exactly
$\sum_{i=1}^mY_i^{(0)}$, as $\pi$ is a permutation. The latter
sum has the same distribution as $\sum_{i=1}^mY_i$ and is independent of $D$. Thus, we obtain
\[
\begin{aligned}
    \frac{m-1}{m}\EE\left(\left\|\sum_{i=1}^mY_i\right\|^p\right)
&=\EE\left(\1_D\left\|\sum_{i=1}^mY_i^{(0)}\right\|^p\right)\\
&=\EE\left(\mathbf{1}_D\left\|\sum_{a=1}^mU_a\right\|^p\right)\\
&\leq\EE\left(\left\|\sum_{a=1}^mU_a\right\|^p\right)\\
&\leq (2C)^p(1+\log 2)m\EE(\|U_1\|^p)
     =(2C)^p(1+\log 2)\sum_{i=1}^m\EE\|Y_i\|^p.
\end{aligned}
\]
This implies 
\[
\EE\left(\left\|\sum_{i=1}^mY_i\right\|^p\right) \le \frac{m}{m-1} (2C)^p(1+\log 2)\sum_{i=1}^m\EE\|Y_i\|^p \le 2 (2C)^p(1+\log 2)\sum_{i=1}^m\EE\|Y_i\|^p
\]
and so we obtain $\eqref{eqn:Woy}$ and we are done.

\section{Weak type bounds for generalised truncations}
Throughout this section, fix $1< p<r\leq2$, and suppose that $\seq{X_{i}}$, the truncations
$\seq{X_{i}(u)}$, a nonnegative random variable $X$, and a constant
$C_{0}\geq 1$ satisfy \eqref{H1B} and \eqref{H2B}, as in Theorem \ref{thm:intro-rio-banach}.  

We now define the analogues of the objects defined in Section \ref{sec:pairwise} for the generalised truncation case. Firstly, we fix $\tau\geq1$ (we cannot take $\tau >0$ as in Section \ref{sec:pairwise}, as the generalised truncations, $\seq{X_{i}(u)}$, are only defined for $u \ge 1$). Again, for every $M\geq0$, set $a_{M}:=\tau2^{M/p}$. Furthermore, set
\[
 Z_{i,M}:=X_{i}(a_{M})-\EE(X_{i}(a_{M}))\mbox{ and }
 S_{n,M}:=\sum_{i=1}^{n}Z_{i,M}.
\]
In addition, set
\[
 Y_{i,M}:=X_{i}-X_{i}(a_{M})-\EE(X_{i}-X_{i}(a_{M}))\mbox{ and }
 R_{n,M}:=\sum_{i=1}^{n}Y_{i,M}
\]
and
\[
 T_{N}(\tau):=2^{-N/p}V^{r}(\seq{S_{n,N}};[0;2^{N})).
\]

\begin{proposition}\label{prop:rio-var-global}
We have
\begin{equation}
 V^{r}(\seq{B_{n}})\lesssim_{p,r}\mathcal{Q}_{\tau}+\mathcal{R}_{\tau},
\end{equation}
where
\[
 \mathcal{R}_{\tau}:=\sum_{N=0}^{\infty}2^{-N/p}
                   \sum_{i=1}^{2^{N+1}}\|Y_{i,N+1}\|
\mbox{ and }
 \mathcal{Q}_{\tau}:=\left(\sum_{N=0}^{\infty}T_{N}(\tau)^{r}\right)^{1/r}.
\]
\end{proposition}

\begin{proof}
The proof is exactly the same as Proposition \ref{prop:QR:decomp}.
\end{proof}
We now define the following objects, exactly as in Section \ref{sec:pairwise}. Concretely, for $N\geq1$, an integer $0\leq i<2^{N}$, and $0\leq M\leq N$,
set $i_{M}:=2^{M}\lfloor 2^{-M}i\rfloor$. As in Section \ref{sec:pairwise}, we have, for $0\leq i<2^{N}$, 
\[
 S_{i,N}=\sum_{M=0}^{N-1}U_{M,N}(i)+\sum_{M=1}^{N}W_{M,N}(i)
\]
where 
\[
 U_{M,N}(i):=S_{i_{M},M}-S_{i_{M+1},M},
\]
and 
\[
 W_{M,N}(i):=S_{i,M}-S_{i,M-1}-S_{i_{M},M}+S_{i_{M},M-1}.
\]
We must define an additional object, namely
\[
 U^{(0)}_{M,N}(i):=S_{i_{M},0}-S_{i_{M+1},0}.
\]
For $m\geq1$ set $L_{i,m}:=X_{i}(a_{m})-X_{i}(a_{m-1})$, so that
$Z_{i,m}-Z_{i,m-1}=L_{i,m}-\EE(L_{i,m})$. In addition, take
\[
 d_{m}:=C_{0}\left(a_{m}^{p-1}\EE(X\1_{\{X>a_{m-1}\}})
                  +a_{m}^{p-2}\EE(X^{2}\wedge a_{m}^{2})\right)
\]
for $m\ge 1$ and $d_0 =0$. Lastly, define
\[
 h_{M}^{1/r}:=\tau^{1-p/r}
      \sum_{m=1}^{M}2^{-\theta(M-m)/r}d_{m}^{1/r}
\]
where $\theta:=r/p-1$. The following Lemma is where the assumption that $p>1$ is used crucially.
\begin{lemma}
\label{eq:h-sum2}
    \[
\sum_{M=0}^{\infty}h_{M}
\lesssim_{p,r}\tau^{r-p}C_{0}\EE(X^{p}).
\]
\end{lemma}
\begin{proof}
   Let $k_{j}:=2^{-\theta j/r}$ for $j\geq0$.
Since $d_{0}=h_{0}=0$, the definition of $h_{M}$ gives
\[
 h_{M}^{1/r}
 =\tau^{1-p/r}\sum_{m=0}^{M}k_{M-m}d_{m}^{1/r}
 =\tau^{1-p/r}(k*d^{1/r})_{M}.
\]
Thus, by Young's inequality,
\begin{align*}
 \left(\sum_{M=0}^{\infty}h_{M}\right)^{1/r}
 &=\tau^{1-p/r}\|(k*d^{1/r})_n\|_{\ell^{r}}\\
 &\leq\tau^{1-p/r}\|k_n\|_{\ell^{1}}\|d_n^{1/r}\|_{\ell^{r}}\\
 &=\frac{\tau^{1-p/r}}{1-2^{-\theta/r}}
   \left(\sum_{m=1}^{\infty}d_{m}\right)^{1/r},
\end{align*}
Thus,
\[
 \sum_{M=0}^{\infty}h_{M}
 \leq\frac{\tau^{r-p}}{(1-2^{-\theta/r})^{r}}
      \sum_{m=1}^{\infty}d_{m}
\]
It remains to bound $\sum_{m=1}^{\infty}d_{m}$. Recall that 
\[
 d_{m}=C_{0}\left(
 a_{m}^{p-1}\EE(X\1_{\{X>a_{m-1}\}})
 +a_{m}^{p-2}\EE(X^{2}\wedge a_{m}^{2})\right)
 \mbox{ and } a_{m}=\tau2^{m/p}.
\]
For the first term, fix $x>0$. If there exists $m\geq1$ with
$a_{m-1}<x$, let $L$ be the largest such integer. Then
$a_{L}=2^{1/p}a_{L-1}<2^{1/p}x$, and hence, crucially using that $p >1$
\begin{align*}
 x\sum_{\{m\geq1:a_{m-1}<x\}}a_{m}^{p-1}
 &=xa_{L}^{p-1}\sum_{j=0}^{L-1}2^{-j(p-1)/p}\\
 &\leq\frac{2^{(p-1)/p}}{1-2^{-(p-1)/p}}x^{p}.
\end{align*}
If there is no such $m$, the sum is zero.

For the second term, fix $x>0$ and let $L\geq1$ be the least integer
such that $a_{L}\geq x$. Thus,
\[
 \sum_{m=1}^{\infty}a_{m}^{p-2}(x^{2}\wedge a_{m}^{2})
 =\sum_{m=1}^{L-1}a_{m}^{p}
  +x^{2}\sum_{m=L}^{\infty}a_{m}^{p-2}.
\]

If $L=1$, the first sum is empty. If $L\geq2$, then $a_{L-1}<x$
by the minimality of $L$. Thus,
\[
 \sum_{m=1}^{L-1}a_{m}^{p}
 =a_{L-1}^{p}\sum_{j=0}^{L-2}2^{-j}
 \leq 2a_{L-1}^{p}
 \leq 2x^{p}.
\]
Thus the first sum is at most $2x^{p}$ in either case.

For the second sum, writing $m=L+j$ gives
$a_{L+j}=a_{L}2^{j/p}$. Hence
\begin{align*}
 x^{2}\sum_{m=L}^{\infty}a_{m}^{p-2}
 &=x^{2}a_{L}^{p-2}\sum_{j=0}^{\infty}2^{-j(2-p)/p}\\
 &=\frac{x^{2}a_{L}^{p-2}}{1-2^{-(2-p)/p}}
 \leq\frac{x^{p}}{1-2^{-(2-p)/p}}.
\end{align*}
Here $p<2$ ensures that the geometric series converges.

Combining the two bounds yields
\[
 \sum_{m=1}^{\infty}a_{m}^{p-2}(x^{2}\wedge a_{m}^{2})
 \leq 2x^{p}+\frac{x^{p}}{1-2^{-(2-p)/p}}.
\]
The same bound holds for $x=0$, since every summand is then zero. Taking $x=X$ and integrating gives
\[
 \sum_{m=1}^{\infty}d_{m}
 \leq C_{0}\left(
       \frac{2^{(p-1)/p}}{1-2^{-(p-1)/p}}
       +2+\frac{1}{1-2^{-(2-p)/p}}\right)\EE(X^{p})
\]
and the result follows.
\end{proof}
We now prove an analogue of Lemma \ref{lem:U}, where we can use $\eqref{H2B}$ to avoid the $r$-moment bound \eqref{eq:U:type:p}.
\begin{lemma}\label{lem:rio-var-U}
For $0\leq M<N$, we have
\begin{align}
 &2^{-N/p}\bigl\|V^{r}(\seq{U_{M,N}(i)-U^{(0)}_{M,N}(i)};[0;2^{N}))\bigr\|_{L_r}
\lesssim_{r}2^{-\theta(N-M)/r}h_{M}^{1/r}. \label{eq:U-bound2}
\end{align}
 Furthermore, we have
\begin{equation}\label{eq:U-low}
 2^{-N/p}\bigl\|V^{r}(\seq{U^{(0)}_{M,N}(i)};[0;2^{N}))\bigr\|_{L_2}\\
\lesssim_{r}2^{-\theta N/r}2^{M(1/2-1/r)}\bigl(C_{0}\EE(X^{2}\wedge\tau^{2})\bigr)^{1/2}.
\end{equation}
\end{lemma}

\begin{proof}
The proof starts in the same way as Lemma \ref{lem:U}. Fix $i\in[0;2^{N})$ and take $0\leq b<2^{N-M-1}$ and $I_b, I_b^-,I_b^+$ be as in the proof of Lemma \ref{lem:U}. Then, again 
$i\in I_{b}$ and on $I_{b}^{-}$ we have $U_{M,N}(i)=0$. Furthermore, on $I_{b}^{+}$, we have $U_{M,N}(i)$ is the constant
\[
 Q_{b,M}:=\sum_{j=b2^{M+1}+1}^{b2^{M+1}+2^{M}}Z_{j,M}.
\]
On these same two halves $U^{(0)}_{M,N}$ is zero and the constant
$Q^{(0)}_{b,M}:=\sum_{j=b2^{M+1}+1}^{b2^{M+1}+2^{M}}Z_{j,0}$,
respectively. By the exact same argument as in the proof of Lemma \ref{lem:U}, we have
\[
 V^r(\seq{U_{M,N}(i)};[0;2^N))^r
 \lesssim_r
 \sum_{b<2^{N-M-1}}\|Q_{b,M}\|^r.
\]
In addition, one can show,
\begin{align}
 V^{r}(\seq{U_{M,N}(i)-U^{(0)}_{M,N}(i)};[0;2^{N}))^{r}
 &\lesssim_r\sum_{b<2^{N-M-1}}\|Q_{b,M}-Q^{(0)}_{b,M}\|^{r},
 \label{eq:U-halves}\\
 V^{r}(\seq{U^{(0)}_{M,N}(i)};[0;2^{N}))^{r}
 &\lesssim_r\sum_{b<2^{N-M-1}}\|Q^{(0)}_{b,M}\|^{r}.
 \label{eq:U-low-halves}
\end{align}
In the proof of Lemma \ref{lem:U}, we then appealed to the von Bahr–Esseen inequality. Here, we have to argue slightly differently.  We have
\[
 Q_{b,M}-Q^{(0)}_{b,M}
=\sum_{j=b2^{M+1}+1}^{b2^{M+1}+2^{M}}Z_{j,M}-Z_{j,0}=\sum_{j=b2^{M+1}+1}^{b2^{M+1}+2^{M}}\sum_{m=1}^{M}Z_{j,m}-Z_{j,m-1}=\sum_{m=1}^{M}\sum_{j=b2^{M+1}+1}^{b2^{M+1}+2^{M}}L_{j,m}-\EE(L_{j,m}).
\]
Fix $1 \le m \le M$. The triangle inequality and \eqref{H1B} give
\begin{equation}
\label{eq:layer-mean}
 \EE(\|L_{i,m}\|)\leq\EE(\|X_{i}-X_{i}(a_{m})\|)
                  +\EE(\|X_{i}-X_{i}(a_{m-1})\|)
 \leq2C_{0}\EE(X\1_{\{X>a_{m-1}\}})\le 2a_m^{1-p}d_m.
\end{equation}
Thus, we have
\begin{equation*}
\EE\left(\left\|\sum_{j=b2^{M+1}+1}^{b2^{M+1}+2^{M}} L_{j,m}-\EE(L_{j,m})\right\|\right)\le 2\sum_{j=b2^{M+1}+1}^{b2^{M+1}+2^{M}}\EE(\|L_{j,m}\|)\leq  2^{M+2}a_m^{1-p}d_m.
\end{equation*}
 The triangle inequality in $L_2$ and \eqref{H2B} give
\begin{align*}
\left\|\sum_{j=b2^{M+1}+1}^{b2^{M+1}+2^{M}}L_{j,m}-\EE(L_{j,m})\right\|_{L_2}
&\le \left\|\sum_{j=b2^{M+1}+1}^{b2^{M+1}+2^{M}}X_j(a_m)-\EE(X_j(a_m))\right\|_{L_2}\\ &\quad+ \left\|\sum_{j=b2^{M+1}+1}^{b2^{M+1}+2^{M}}X_j(a_{m-1})-\EE(X_j(a_{m-1}))\right\|_{L_2}\\ 
 &\leq2\bigl(C_{0}2^{M}\EE(X^{2}\wedge a_{m}^{2})\bigr)^{1/2}\le 2\bigl(2^{M}a_m^{2-p}d_m\bigr)^{1/2} .
\end{align*}
For each $y$, one has $|y|^r \le a_m^{r-1}|y| + a_m^{r-2}|y|^2$
since, for $|y|\leq a_{m}$, one has $|y|^{r}\leq a_{m}^{r-1}|y|$, and for
$|y|>a_{m}$ we have $|y|^{r}\leq a_{m}^{r-2}|y|^{2}$. Consequently,
\begin{align*}
    \EE\left(\left\|\sum_{j=b2^{M+1}+1}^{b2^{M+1}+2^{M}} L_{j,m}-\EE(L_{j,m})\right\|^r\right) &\le a_m^{r-1}\EE\left(\left\|\sum_{j=b2^{M+1}+1}^{b2^{M+1}+2^{M}} L_{j,m}-\EE(L_{j,m})\right\|\right)\\
    &+ a_m^{r-2}\EE\left(\left\|\sum_{j=b2^{M+1}+1}^{b2^{M+1}+2^{M}} L_{j,m}-\EE(L_{j,m})\right\|^2\right)\\
    &\le2^{M+3}a_m^{r-p}d_m.
\end{align*}
Thus,
\[
 \|Q_{b,M}-Q^{(0)}_{b,M}\|_{L_r}
 \le\sum_{m=1}^{M}\left\|\sum_{j=b2^{M+1}+1}^{b2^{M+1}+2^{M}}L_{j,m}-\EE(L_{j,m})\right\|_{L_r}\lesssim_r \sum_{m=1}^{M} 2^{M/r}a_m^{1-p/r}d_m^{1/r} .
\]
Taking expectations
in \eqref{eq:U-halves} gives
\begin{align*}
 &2^{-N/p}\bigl\|V^{r}(\seq{U_{M,N}(i)-U^{(0)}_{M,N}(i)};[0;2^{N}))\bigr\|_{L_r}\\
 &\quad\lesssim_{r}2^{-N/p}2^{(N-M)/r}2^{M/r}
                    \sum_{m=1}^{M}a_{m}^{1-p/r}d_{m}^{1/r}\\
 &\quad=\tau^{1-p/r}\sum_{m=1}^{M}2^{-\theta(N-m)/r}d_{m}^{1/r}
       =2^{-\theta(N-M)/r}h_{M}^{1/r},
\end{align*}
since $\theta/r=1/p-1/r$. This proves \eqref{eq:U-bound2}. It remains to prove \eqref{eq:U-low}. We have
\[
 Q^{(0)}_{b,M}
 =\sum_{j=b2^{M+1}+1}^{b2^{M+1}+2^{M}}Z_{j,0}
 =\sum_{j=b2^{M+1}+1}^{b2^{M+1}+2^{M}}
      X_{j}(\tau)-\EE(X_{j}(\tau)).
\]
Thus, \eqref{H2B} implies
\begin{align*}
\EE\left(\left\|Q^{(0)}_{b,M}\right\|^{2}\right)
=\EE\left(\left\|\sum_{j=b2^{M+1}+1}^{b2^{M+1}+2^{M}}
       X_{j}(\tau)-\EE(X_{j}(\tau))\right\|^2\right)\leq C_{0}2^{M}\EE(X^{2}\wedge\tau^{2})
   \end{align*}
Now, since $r\leq2$, we have $2/r\geq1$. Thus, we may take the
$L_{2/r}$-norm in \eqref{eq:U-low-halves} and apply Minkowski's
inequality. This gives
\begin{align*}
 \bigl\|V^{r}(\seq{U^{(0)}_{M,N}(i)};[0;2^{N}))\bigr\|_{L_2}^{r}
 &=
 \left\|\bigl(V^{r}(\seq{U^{(0)}_{M,N}(i)};[0;2^{N}))\bigr)^{r}\right\|_{L_{2/r}}\\
 &\lesssim_{r}
 \left\|\sum_{b=0}^{2^{N-M-1}-1}\|Q^{(0)}_{b,M}\|^{r}\right\|_{L_{2/r}}\\
 &\leq
 \sum_{b=0}^{2^{N-M-1}-1}\left\|\|Q^{(0)}_{b,M}\|^{r}\right\|_{L_{2/r}}\\
 &=
 \sum_{b=0}^{2^{N-M-1}-1}
       \left(\EE\left(\|Q^{(0)}_{b,M}\|^{2}\right)\right)^{r/2}\\
 &\leq
 2^{N-M-1}\bigl(C_{0}2^{M}\EE(X^{2}\wedge\tau^{2})\bigr)^{r/2}.
\end{align*}
Taking $r$-th roots and multiplying by $2^{-N/p}$ therefore gives
\begin{align*}
 2^{-N/p}\bigl\|V^{r}(\seq{U^{(0)}_{M,N}(i)};[0;2^{N}))\bigr\|_{L_2}
 &\lesssim_r
 2^{-N/p}2^{(N-M)/r}2^{M/2}
       \bigl(C_{0}\EE(X^{2}\wedge\tau^{2})\bigr)^{1/2}\\
 &=
 2^{-\theta N/r}2^{M(1/2-1/r)}
       \bigl(C_{0}\EE(X^{2}\wedge\tau^{2})\bigr)^{1/2},
\end{align*}
where we used $2^{(N-M-1)/r}\leq2^{(N-M)/r}$ and
$\theta/r=1/p-1/r$. This proves \eqref{eq:U-low}.
\end{proof}
We now prove an analogue of Lemma \ref{lem:W} that does not appeal to pairwise independence.
\begin{lemma}\label{lem:W2}\label{lem:rio-var-W}
For $1\leq M\leq N$, we have
\begin{equation}\label{eq:W-bound2}
 2^{-N/p}\bigl\|V^{r}(W_{M,N}(i);[0;2^{N}))\bigr\|_{L_r}
 \lesssim_{r}2^{-\theta(N-M)/r}
       \left(\tau^{1-p/r}d_{M}^{1/r}+\tau^{1-p}d_{M}\right).
\end{equation}
\end{lemma}

\begin{proof}
By arguing in the exact same way as the proof of Lemma \ref{lem:W}, one can show,
\[
  V^r(\seq{W_{M,N}(i)};[0;2^N))^r
 \lesssim_r \sum_{b<2^{N-M}} V^r(\seq{W_{M,N}(i)};[b2^{M};(b+1)2^{M}))^r.
\]
and
\begin{align*}
 V^{r}(W_{M,N}(i);[b2^{M};(b+1)2^{M}))
 &\leq\sum_{i=b2^{M}+1}^{(b+1)2^{M}}\|L_{i,M}-\EE(L_{i,M})\|\\
 &\leq\sum_{i=b2^{M}+1}^{(b+1)2^{M}}\|L_{i,M}\|+\sum_{i=b2^{M}+1}^{(b+1)2^{M}}\EE(\|L_{i,M}\|).
\end{align*}
Define
\[
 K_{b}:=\frac{1}{a_{M}}\sum_{i=b2^{M}+1}^{(b+1)2^{M}}\|L_{i,M}\|\mbox{ and }
 \lambda_{M}:=2\frac{2^{M}}{a_{M}^{p}}d_{M}
             =\frac{2}{\tau^{p}}d_{M}.
\]
Now, \eqref{eq:layer-mean} gives $\EE(K_{b})\leq \lambda_{M}$.
Thus the above implies
\[
 V^{r}(W_{M,N}(i);[b2^{M};(b+1)2^{M}))\leq a_{M}(K_{b}+\lambda_{M}).
\]
We claim that
\begin{equation}\label{eq:K-moment2}
 \EE\bigl((K_{b}+\lambda_{M})^{r}\bigr)
 \lesssim_{r}\lambda_{M}+\lambda_{M}^{r}.
\end{equation}
Assumption \eqref{H2B}, with $u=a_{M}$ and
$v=a_{M-1}$, gives
\[
 \operatorname{Var}\left(\sum_{i=b2^{M}+1}^{(b+1)2^{M}}\|L_{i,M}\|\right)
 \leq C_{0}2^{M}\EE(X^{2}\wedge a_{M}^{2})
 \leq2^{M}a_{M}^{2-p}d_{M}.
\]
Dividing by $a_{M}^{2}$ gives $\operatorname{Var}(K_{b})\leq\lambda_{M}/2$.
In particular,
\[
 \EE(K_{b}^{2})=\operatorname{Var}(K_{b})+\EE(K_{b})^{2}
 \leq\lambda_{M}+\lambda_{M}^{2}.
\]

We now consider two cases. First assume $\lambda_{M}\leq1$. For
$0\leq x\leq1$ we have $x^{r}\leq x$, and for $x>1$ we have
$x^{r}\leq x^{2}$. Thus,
\[
 \EE(K_{b}^{r})\leq\EE(K_{b})+\EE(K_{b}^{2})
 \leq2\lambda_{M}+\lambda_{M}^{2}\leq3\lambda_{M}.
\]
Using $(x+y)^{r}\leq2^{r-1}(x^{r}+y^{r})$ for $x,y\geq0$ gives
\eqref{eq:K-moment2} in this case. If $\lambda_{M}>1$, Jensen's
inequality and $\lambda_{M}\leq\lambda_{M}^{2}$ give
\begin{align*}
 \EE\bigl((K_{b}+\lambda_{M})^{r}\bigr)
 &\leq\left(\EE\bigl((K_{b}+\lambda_{M})^{2}\bigr)\right)^{r/2}\\
 &\leq\left(2\EE(K_{b}^{2})+2\lambda_{M}^{2}\right)^{r/2}
 \leq6^{r/2}\lambda_{M}^{r}.
\end{align*}
Thus \eqref{eq:K-moment2} holds in both cases. It follows that
\[
 \EE\bigl(V^{r}(W_{M,N}(i);[b2^{M};(b+1)2^{M}))^{r}\bigr)
 \lesssim_{r} a_{M}^{r}(\lambda_{M}+\lambda_{M}^{r}).
\]
Summing over $b<2^{N-M}$ and using the inequality at
the start of the proof, we obtain
\begin{align*}
 2^{-Nr/p}\EE\bigl(V^{r}(W_{M,N}(i);[0;2^{N}))^{r}\bigr)
 &\lesssim_{r}2^{-\theta(N-M)}\tau^{r}(\lambda_{M}+\lambda_{M}^{r})\\
 &\lesssim_{r}2^{-\theta(N-M)}
      \left(\tau^{r-p}d_{M}+\tau^{r(1-p)}d_{M}^{r}\right).
\end{align*}
In the above, we use
\[
 2^{-Nr/p}a_{M}^{r}2^{N-M}=\tau^{r}2^{-\theta(N-M)}
 \mbox{ and }\frac{\tau^{p}}{2}\lambda_{M}=d_{M}.
\]
Taking $r$-th roots and using $(x+y)^{1/r}\leq x^{1/r}+y^{1/r}$
proves \eqref{eq:W-bound2}.
\end{proof}

\begin{proposition}\label{prop:truncated-budget2}
We have $\mathcal{Q}_{\tau}\leq\mathcal{Q}_{\tau}^{(0)}
+\mathcal{Q}_{\tau}^{(1)}$, where
\begin{align*}
 \mathcal{Q}_{\tau}^{(0)}
 &:=\left(\sum_{N=0}^{\infty}
     \bigl(2^{-N/p}V^{r}(\seq{S_{i,0}};[0;2^{N}))\bigr)^{r}\right)^{1/r},\\
 \mathcal{Q}_{\tau}^{(1)}
 &:=\left(\sum_{N=0}^{\infty}
     \bigl(2^{-N/p}V^{r}(\seq{S_{i,N}-S_{i,0}};[0;2^{N}))\bigr)^{r}\right)^{1/r}.
\end{align*}
Furthermore,
\begin{align}
 \EE\bigl((\mathcal{Q}_{\tau}^{(1)})^{r}\bigr)
 &\lesssim_{p,r}\tau^{r-p}C_{0}\EE(X^{p})
       +\tau^{r(1-p)}\bigl(C_{0}\EE(X^{p})\bigr)^{r},\label{eq:truncated-budget2}\\
 \EE\bigl((\mathcal{Q}_{\tau}^{(0)})^{2}\bigr)
 &\lesssim_{p,r} C_{0}\EE(X^{2}\wedge\tau^{2})
 \leq C_{0}\tau^{2-p}\EE(X^{p}). \label{eq:truncated-budget-low}
\end{align}
\end{proposition}

\begin{proof}
The first assertion follows by writing $S_{i,N}=(S_{i,N}-S_{i,0})+S_{i,0}$,
applying Lemma~\ref{lem:subadditivity} on $[0;2^{N})$, and Minkowski’s inequality on $\ell^r$. Set $k_{j}:=2^{-\theta j/r}$, recalling 
$\theta:=r/p-1>0$,
\[
\|k\|_{\ell^{1}}=\sum_{j=0}^{\infty}2^{-\theta j/r}
                  =\frac{1}{1-2^{-\theta/r}}<\infty.
\]
For $i<2^{N}$, the sum of $U^{(0)}_{M,N}(i)$ from $M=0$ to $N-1$
telescopes to $S_{i,0}$, since $i_{0}=i$, $i_{N}=0$ and $S_{0,0}=0$.
Thus, \eqref{eq:bass-identity}
gives
\[
 S_{i,N}-S_{i,0}=\sum_{M=0}^{N-1}(U_{M,N}(i)-U^{(0)}_{M,N}(i))
                  +\sum_{M=1}^{N}W_{M,N}(i).
\]
By Lemma~\ref{lem:subadditivity}, Minkowski's inequality,
\eqref{eq:U-bound2} and \eqref{eq:W-bound2}, we have
\begin{align*}
 &2^{-N/p}\bigl\|V^{r}(\seq{S_{i,N}-S_{i,0}};[0;2^{N}))\bigr\|_{L_r}\\
 &\quad\leq\sum_{M=0}^{N-1}2^{-N/p}
           \bigl\|V^{r}(\seq{U_{M,N}(i)-U^{(0)}_{M,N}(i)};[0;2^{N}))\bigr\|_{L_r}
       +\sum_{M=1}^{N}2^{-N/p}\bigl\|V^{r}(\seq{W_{M,N}(i)};[0;2^{N}))\bigr\|_{L_r}\\
 &\quad\lesssim_{r} (k*h^{1/r})_{N}
          +\tau^{1-p/r}(k*d^{1/r})_{N}+\tau^{1-p}(k*d)_{N},
\end{align*}
Now, we have,
\[
 \bigl(\EE((\mathcal{Q}_{\tau}^{(1)})^{r})\bigr)^{1/r}
 =\left(\sum_{N=0}^{\infty}2^{-Nr/p}
     \bigl\|V^{r}(\seq{S_{i,N}-S_{i,0}};[0;2^{N}))\bigr\|_{L_r}^{r}
   \right)^{1/r}.
\]
Taking the $\ell^{r}$-norm of the preceding bound and applying Young's inequality, yields
\[
 \bigl(\EE((\mathcal{Q}_{\tau}^{(1)})^{r})\bigr)^{1/r}
 \lesssim_{r}\|k_n\|_{\ell^{1}}
 \left(\|h_n^{1/r}\|_{\ell^{r}}+\tau^{1-p/r}\|d_n^{1/r}\|_{\ell^{r}}
                              +\tau^{1-p}\|d_n\|_{\ell^{r}}\right).
\]
 Now
$\|h^{1/r}_n\|_{\ell^{r}}^{r}=\sum_{M}h_{M}$ is bounded by Lemma \ref{eq:h-sum2},
$\|d^{1/r}\|_{\ell^{r}}^{r}=\sum_{M}d_{M}$ is bounded by the proof of Lemma \ref{eq:h-sum2}, and $\|d\|_{\ell^{r}}\leq\sum_{M}d_{M}$.
Raising to the $r$-th power and using
$(x+y+z)^{r}\leq3^{r-1}(x^{r}+y^{r}+z^{r})$ proves \eqref{eq:truncated-budget2}.

For \eqref{eq:truncated-budget-low}, using
$S_{i,0}=\sum_{M=0}^{N-1}U^{(0)}_{M,N}(i)$ and Lemma~\ref{lem:subadditivity} gives
\[
 V^{r}(\seq{S_{i,0}};[0;2^{N}))
 \leq\sum_{M=0}^{N-1}V^{r}(U^{(0)}_{M,N};[0;2^{N})).
\]
Taking the $L_2$-norm, applying the triangle inequality in
$L_2$, and then using \eqref{eq:U-low}, we obtain
\begin{align*}
 &2^{-N/p}\bigl\|V^{r}(\seq{S_{i,0}};[0;2^{N}))\bigr\|_{L_2}\\
 &\quad\leq\sum_{M=0}^{N-1}2^{-N/p}
          \bigl\|V^{r}(U^{(0)}_{M,N};[0;2^{N}))\bigr\|_{L_2}\\
 &\quad\lesssim_{r}
  2^{-\theta N/r}\bigl(C_{0}\EE(X^{2}\wedge\tau^{2})\bigr)^{1/2}
  \sum_{M=0}^{N-1}2^{M(1/2-1/r)}\\
 &\quad\leq
  N2^{-\theta N/r}\bigl(C_{0}\EE(X^{2}\wedge\tau^{2})\bigr)^{1/2}.
\end{align*}
In the last inequality we used $r\leq2$, so that $1/2-1/r\leq0$.

Since $2/r\geq1$, we may apply Minkowski's
inequality in $L_{2/r}$ to the sum over $N$. This gives
\begin{align*}
 &\left(\EE\left(
   \left(\sum_{N=1}^{\infty}
     \left(2^{-N/p}V^{r}(\seq{S_{i,0}};[0;2^{N}))\right)^{r}
   \right)^{2/r}\right)\right)^{r/2}\\
 &\quad=
 \left\|\sum_{N=1}^{\infty}
   \left(2^{-N/p}V^{r}(\seq{S_{i,0}};[0;2^{N}))\right)^{r}
 \right\|_{L_{2/r}}\\
 &\quad\leq\sum_{N=1}^{\infty}
 \left\|\left(2^{-N/p}V^{r}(\seq{S_{i,0}};[0;2^{N}))\right)^{r}
 \right\|_{L_{2/r}}\\
 &\quad=\sum_{N=1}^{\infty}
 \left(2^{-N/p}\bigl\|V^{r}(\seq{S_{i,0}};[0;2^{N}))\bigr\|_{L_2}\right)^{r}\\
 &\quad\lesssim_{r}
 \bigl(C_{0}\EE(X^{2}\wedge\tau^{2})\bigr)^{r/2}
 \sum_{N=1}^{\infty}N^{r}2^{-\theta N}.
\end{align*}
For the second equality we used $\||Y|^{r}\|_{L_{2/r}}=(\EE(|Y|^{2}))^{r/2}=\|Y\|_{L_2}^{r}$. Raising both sides to the power $2/r$ gives
\[
 \EE\bigl((\mathcal{Q}_{\tau}^{(0)})^{2}\bigr)
 \lesssim_{r}
 C_{0}\EE(X^{2}\wedge\tau^{2})
 \left(\sum_{N=1}^{\infty}N^{r}2^{-\theta N}\right)^{2/r}.
\]
 Hence
\[
 \EE\bigl((\mathcal{Q}_{\tau}^{(0)})^{2}\bigr)
 \lesssim_{p,r}C_{0}\EE(X^{2}\wedge\tau^{2})
\]
and we are done.
\end{proof}

\begin{proposition}\label{prop:rio-var-remainder}
We have
\begin{equation}\label{eq:R-expectation2}
 \EE(\mathcal{R}_{\tau})\lesssim_{p}\tau^{1-p}C_{0}\EE(X^{p})
\end{equation}
\end{proposition}

\begin{proof}
Since \eqref{H1B} gives
\[
 \EE(\|Y_{i,N+1}\|)\leq2\EE(\|X_{i}-X_{i}(a_{N+1})\|)
 \leq2C_{0}\EE(X\1_{\{X>\tau2^{(N+1)/p}\}}),
\]
the result follows by the exact same argumentation as Proposition \ref{prop:R:E}.
\end{proof}

\begin{proof}[Proof of Theorem \ref{thm:intro-rio-banach}]
By Lemma \ref{lem:monotone-r} we may assume $r\le2$. For the case $p>1$, set $A:=C_{0}\EE(X^{p})$. Propositions~\ref{prop:truncated-budget2}, \ref{prop:rio-var-remainder}, \ref{prop:rio-var-global}  and Markov's inequality give, for all $t>0$
\[
 \PP(V^{r}(\seq{B_n})\ge t)\lesssim_{p,r}
 \frac{A\tau^{2-p}}{t^{2}}+\frac{A\tau^{r-p}}{t^{r}}
 +\left(\frac{A\tau^{1-p}}{t}\right)^{r}+\frac{A\tau^{1-p}}{t}.
\]
For $t\geq1$, take $\tau=t$. The right-hand side is at most a
constant times $A/t^{p}+(A/t^{p})^{r}$, and we are done. 
For $0<t<1$, take $\tau=1$. If $A/t^{2}\leq1$, then
\[
 \frac{A}{t^{r}}\leq\frac{A}{t^{2}}\mbox{ and }
 \left(\frac{A}{t}\right)^{r}\leq\frac{A}{t}\leq\frac{A}{t^{2}},
\]
since $r\leq2$ and $A/t\leq1$. If $A/t^{2}>1$, use the bound $1$.
The result follows, since $t^{p}\wedge t^{2}=t^{p}$
for $t\geq1$, and equals $t^{2}$ for $0<t<1$. 
\end{proof}
\section{The counterexample and examples of pairwise type}
\label{subsec:pairwise-examples}
\begin{proof}[Proof of Example~\ref{ex:than:false}]
Fix $1<p\le2$ and $p/(p-1)<q<\infty$. Choose $\alpha$ such that
\[
    \frac{1}{q}<\alpha<1-\frac{1}{p}.
\]
For $n\geq 1$ and $s,t\in(0,1)$, set
\[
    T_n(t,s):=\{nt+s\},
\]
where $\{x\}:=x-\lfloor x\rfloor$. Define $F\colon[0,1)\to\ell_q$ by
\[
    F(x)_{2j-1}:=j^{-\alpha}\cos(2\pi jx)
    \mbox{ and }
    F(x)_{2j}:=j^{-\alpha}\sin(2\pi jx).
\]
Let $F_N$ agree with $F$ on its first $2N$ components and be zero on the
remaining components. Since $\alpha q>1$, we have
\[
    \sup_{x\in[0,1)}\|F(x)-F_N(x)\|_q^q
    =\sup_{x\in[0,1)}\sum_{k>2N}|F(x)_k|^q
    \leq 2\sum_{j>N}j^{-\alpha q}\longrightarrow 0
\]
as $N\to\infty$. Thus $F$ is continuous, as it is the uniform limit of the
continuous functions $F_N$. Moreover,
\[
    \sup_{x\in[0,1)}\|F(x)\|^q
    \leq 2\sum_{j=1}^{\infty}j^{-\alpha q}<\infty.
\]

Take $s,t$ to be independent and uniformly distributed on $(0,1)$, and set
$X_n(t,s):=F(T_n(t,s))$. By the remark immediately following the proof of
Lemma~8.3 in \cite[p.~77]{bobkov2007concentration}, the $T_n(t,s)$ are
pairwise independent and uniformly distributed on $[0,1)$. Applying $F$
to each $T_n(t,s)$ gives that the $X_n$ are pairwise independent and
identically distributed. Since $F$ is bounded, the $X_n$ are bounded and
belong to $L_p(\ell_q)$. Also,
\[
    \EE(X_1)=\int_0^1 F(x)\,dx=0,
\]
where the last equality follows by integrating each sine and cosine
component over $[0,1]$.

It remains to estimate $S_N(t,s)$ from below. Fix $N\geq 1$ and
$(t,s)\in(0,1)^2$. If we partition $[0,1)$ into $6N$ half-open intervals
of equal length, then two of the $6N+1$ points
$0,\{t\},\{2t\},\ldots,\{6Nt\}$ belong to the same interval. Thus there
exist $0\leq a<b\leq 6N$ such that
\[
    |\{bt\}-\{at\}|<\frac{1}{6N}.
\]
Setting $j:=b-a$ and $h:=\lfloor bt\rfloor-\lfloor at\rfloor$, we obtain
$1\leq j\leq 6N$ and
\[
    |jt-h|=|\{bt\}-\{at\}|<\frac{1}{6N}.
\]
For every $1\leq n\leq N$, we therefore have $|2\pi n(jt-h)|<\pi/3$.
Since $h$ is an integer,
\[
    \left|\sum_{n=1}^N e^{2\pi i njt}\right|
    =\left|\sum_{n=1}^N e^{2\pi i n(jt-h)}\right|
    \geq\sum_{n=1}^N\cos\bigl(2\pi n(jt-h)\bigr)
    \geq\frac{N}{2}.
\]
By the definition of $F$ and the periodicity of the exponential,
\[
    (S_N(t,s))_{2j-1}+i(S_N(t,s))_{2j}
    =j^{-\alpha}e^{2\pi i js}\sum_{n=1}^N e^{2\pi i njt}.
\]
Since $\max\{|u|,|v|\}\geq |u+iv|/\sqrt{2}$ for $u,v\in\RR$, it follows
that
\[
\begin{aligned}
    \|S_N(t,s)\|_q
    &\geq\max\bigl\{|(S_N(t,s))_{2j-1}|,|(S_N(t,s))_{2j}|\bigr\}\\
    &\geq\frac{j^{-\alpha}}{\sqrt{2}}
       \left|\sum_{n=1}^N e^{2\pi i njt}\right|
    \geq\frac{N}{2\sqrt{2}(6N)^\alpha},
\end{aligned}
\]
where we used $j\leq 6N$ in the last inequality. Hence
\[
    \frac{\|S_N(t,s)\|}{N^{1/p}}
    \geq\frac{6^{-\alpha}}{2\sqrt{2}}\,N^{1-1/p-\alpha}
    \longrightarrow\infty
\]
for every $(t,s)\in(0,1)^2$, since $\alpha<1-1/p$.
\end{proof}

\begin{proof}[Proof of Theorem ~\ref{rem:ex:pairwise}]
\begin{enumerate}
\item[$(i)$] The case $p=1$ follows from the triangle inequality. Fix $1<p<q\leq 2$
and let $Y_1,\ldots,Y_n$ be centred, pairwise independent $L_p(\BB)$ random
variables. Set
\[
    a:=\left(\sum_{i=1}^n\EE(\|Y_i\|^p)\right)^{1/p}.
\]
If $a=0$, we are done. Otherwise, setting $X_i:=Y_i/a$ gives
\begin{equation}\label{eq:pw-normalization}
    \sum_{i=1}^n\EE(\|X_i\|^p)=1.
\end{equation}
Set $U_i:=X_i\1_{\{\|X_i\|\leq 1\}}$ and
$V_i:=X_i\1_{\{\|X_i\|>1\}}$. Since $x^q\leq x^p$ on $[0,1]$,
\eqref{eq:pw-normalization} gives
\[
    \sum_{i=1}^n\EE(\|U_i\|^q)\leq 1.
\]
The variables $U_i-\EE(U_i)$ are bounded, centred, and pairwise independent. Applying pairwise type $q$, with constant $C_q$, gives
\begin{align*}
    \left\|\sum_{i=1}^n\bigl(U_i-\EE(U_i)\bigr)\right\|_{L_p}
    &\leq\left\|\sum_{i=1}^n\bigl(U_i-\EE(U_i)\bigr)\right\|_{L_q}\\
    &\leq\left(C_q\sum_{i=1}^n\EE(\|U_i-\EE(U_i)\|^q)\right)^{1/q}\\
    &\leq 2C_q^{1/q}\left(\sum_{i=1}^n\EE(\|U_i\|^q)\right)^{1/q}
    \leq 2C_q^{1/q}.
\end{align*}
Now, for the $V_i$, we use pairwise independence and the inequality
$(\sum_i b_i)^{p-1}\leq\sum_i b_i^{p-1}$ for $b_i\geq 0$, recalling that $0<p-1\le 1$. We obtain
\begin{align*}
    \left\|\sum_{i=1}^n\bigl(V_i-\EE(V_i)\bigr)\right\|_{L_p}^p
    &\leq 2^p\left\|\sum_{i=1}^n V_i\right\|_{L_p}^p
    \leq 2^p\EE\left(\left(\sum_{i=1}^n\|V_i\|\right)^p\right)\\
    &= 2^p\EE\left(\left(\sum_{i=1}^n\|V_i\|\right)\left(\sum_{i=1}^n\|V_i\|\right)^{p-1}\right)\\
    &\leq 2^p\sum_{i=1}^n\EE(\|V_i\|^p)
       +2^p\sum_{i\neq j}\EE(\|V_i\|)\EE(\|V_j\|^{p-1})\\
    &\leq 2^p\sum_{i=1}^n\EE(\|V_i\|^p)
       +2^p\left(\sum_{i=1}^n\EE(\|V_i\|^p)\right)^2
    \leq 2^{p+1}.
\end{align*}
Here we used that $\|V_i\|$ is either zero or greater than $1$, so that
both $\|V_i\|$ and $\|V_i\|^{p-1}$ are bounded by $\|V_i\|^p$. The last
inequality follows from \eqref{eq:pw-normalization}.

Since $\EE(X_i)=0$, we have $X_i=(U_i-\EE(U_i))+(V_i-\EE(V_i))$.
The triangle inequality, followed by multiplication by $a$, now gives
\[
    \left\|\sum_{i=1}^n Y_i\right\|_{L_p}
    \leq\bigl(2C_q^{1/q}+2^{1+1/p}\bigr)
         \left(\sum_{i=1}^n\EE(\|Y_i\|^p)\right)^{1/p}.
\]
    \item[$(ii)$] Suppose first that $\BB$ is a Hilbert space and let $X_1,\ldots,X_n$ be
pairwise independent $L_2(\BB)$ random variables with expected value $0$.
For $i\neq j$, we have
$\EE(\langle X_i,X_j\rangle)=\langle\EE(X_i),\EE(X_j)\rangle=0$. Thus
\[
    \EE\left(\left\|\sum_{i=1}^n X_i\right\|^2\right)
    =\sum_{i=1}^n\EE(\|X_i\|^2).
\]
It follows that $\BB$ is of pairwise type $2$. Conversely, suppose that $\BB$ is of pairwise type $2$. The 
nonconstant
Walsh functions,\footnote{Fix $N\in\NN$ and equip $D^N:=\{-1,1\}^N$
with the uniform probability measure. For $1\leq n\leq N$, let
$r_n(x_1,\ldots,x_N):=x_n$. For each $\alpha\subseteq[1;N]$, the
corresponding \emph{Walsh function} is
$r_\alpha:=\prod_{n\in\alpha}r_n$, with $r_\varnothing:=1$.} ($r_\alpha$ for $\alpha \neq \varnothing$)
are centred and pairwise independent. Thus, for any family
$(x_\alpha)_{\alpha\subseteq[1;N]}$ in $\BB$, we may apply the
pairwise type $2$ inequality to the variables $r_\alpha x_\alpha$
with $\alpha\neq\varnothing$. Including the constant term
$x_\varnothing$ by the triangle inequality shows that $\BB$ is of
Walsh type $2$, that is, $\sup_{N\geq1}\omega_{\BB}(2^N)<\infty$
(see \cite[p.~154]{hytonen2017analysisII}). This is equivalent to
$\BB$ being isomorphic to a Hilbert space
(see \cite[p.~157, immediately after (7.50)]{hytonen2017analysisII}).

\item[$(iii)$] For the interpolation assertion, the proof is essentially as in \cite[Proposition 7.1.3]{hytonen2017analysisII}. Fix $0<\theta<1$, put $p:=2/(2-\theta)$ and let
$X_1,\ldots,X_n$ be centred, pairwise independent random variables in
$L_p(B_\theta)$ on $(\Omega,\mathcal{F},\PP)$. Set
$\mathcal{F}_i:=\sigma(X_i)$ and let $D$ be the disjoint union of the
measure spaces $(\Omega,\mathcal{F}_i,\PP)$, $1\leq i\leq n$, with
measure $\PP$ on each copy. Thus a function $f$ on $D$ is a family
$(f_1,\ldots,f_n)$ with each $f_i$ measurable with respect to
$\mathcal{F}_i$. For integrable $(Y+H)$-valued $f_i$, set
\[
    Tf:=\sum_{i=1}^n(f_i-\EE(f_i)).
\]
Since the $\mathcal{F}_i$ are pairwise independent, so are the centred
variables $f_i-\EE(f_i)$. For $f\in L_2(D;H)$, we have 
\[
    \|Tf\|_{L_2(\Omega;H)}^2
    =\sum_{i=1}^n\EE(\|f_i\|_H^2)-\|\EE( f_i)\|_H^2\le \sum_{i=1}^n\EE(\|f_i\|_H^2)
    =\|f\|_{L_2(D;H)}^2.
\]
At the other endpoint the triangle inequality gives
\[
    \|Tf\|_{L_1(\Omega;Y)}
    \leq 2\sum_{i=1}^n\EE\|f_i\|_Y=2\|f\|_{L_1(D;Y)}.
\]
 By \cite[Theorem~C.2.6]{hytonen2016analysisI},
complex interpolation of the two bounds for $T$ gives
\[
    \|Tf\|_{L_p(\Omega;B_\theta)}
    \leq 2^{1-\theta}\|f\|_{L_p(D;B_\theta)}.
\]
Here we use the isometric identity
$[L_1(U;Y),L_2(U;H)]_\theta=L_p(U;B_\theta)$ for $U=D$ and $U=\Omega$,
which follows from \cite[Theorem~2.2.6]{hytonen2016analysisI},
since $1/p=(1-\theta)+\theta/2$.
Taking $f_i=X_i$ and raising to the $p$-th power gives
\[
    \EE\left(\left\|\sum_{i=1}^n X_i\right\|_{B_\theta}^p\right)
    \leq 2^{p(1-\theta)}
         \sum_{i=1}^n\EE\|X_i\|_{B_\theta}^p= 
2^{2-p} \sum_{i=1}^n\EE\|X_i\|_{B_\theta}^p
\]
since $p(1-\theta)=2-p$. The case $\theta=0$ follows from the triangle inequality in $Y$ and the case $\theta =1$ is due to $H$ being a Hilbert space.

\item[$(iv)$] Next, fix $1\leq p\leq 2$ and take centred, pairwise independent random
variables $X_1,\ldots,X_n$ in $L_p(\ell_p)$. For each $j$, their $j$-th
coordinates are centred, pairwise independent random variables in
$L_p(\RR)$. The real-valued
von Bahr--Esseen inequality for pairwise independent random variables
\cite[Theorem~2.1]{chen2014bahr} gives
\begin{align*}
    \EE\left(\left\|\sum_{i=1}^n X_i\right\|^p\right)
    &=\sum_{j=1}^\infty\EE\left(\left|\sum_{i=1}^n X_i(j)\right|^p\right)\\
    &\leq C_p\sum_{j=1}^\infty\sum_{i=1}^n\EE(|X_i(j)|^p)
    =C_p\sum_{i=1}^n\EE(\|X_i\|^p).
\end{align*}
Thus $\ell_p$ is of pairwise type $p$. 

Finally, take $q>2$. If $p>q'$ then $q>p/(p-1)$ and the bounded random variables in
Example~\ref{ex:than:false} satisfy
\[
    \|S_N\|
    \geq\frac{6^{-\alpha}}{2\sqrt{2}}\,N^{1-\alpha}.
\]
 Since $p(1-\alpha)>1$, the $p$-th moment
of $\|S_N\|$ grows faster than $N$, while
$\sum_{i=1}^N\EE(\|X_i\|^p)=N\EE(\|X_1\|^p)$ by identical
distribution. This rules out \eqref{eqn:Woy} and so $\ell_q$ is not of pairwise type $p$.

To see that $\ell_q$ is of pairwise type $q'$, observe that by
\cite[Theorem~4.2.1(a) and Section~5.6, p.~121]{bergh1976interpolation},
for every $0<\theta<1$ we have, isometrically,
\[
    [c_0,\ell_2]_\theta
    =[\ell_2,c_0]_{1-\theta}
    =\ell_{2/\theta}.
\]
Taking $\theta:=2/q$ and applying the interpolation result above with
$Y=c_0$ and $H=\ell_2$, we obtain that $\ell_q$ is of pairwise type $ p_\theta =q'$.
\end{enumerate}

\end{proof}
\begin{remark}\label{rem:vBE}
    Our proof of the monotonicity of pairwise type, Theorem~\ref{rem:ex:pairwise}$(i)$,
    gives an explicit constant. Concretely, if $\BB$ is of pairwise type $q$ with constant $C_q$ and
    $1\le p<q$, then $\BB$ is of pairwise type $p$ with constant
    $\left(2C_q^{1/q}+2^{1+1/p}\right)^p$. Since $\RR$, and more generally any Hilbert
    space, is of pairwise type $2$ with constant $1$, we obtain the following
    generalisation of the von Bahr--Esseen inequality: for every $1\le p\le 2$ and all
    centred, pairwise independent random variables $Y_1,\dots,Y_n$ in $L_p$, we have
    \[
    \EE\left(\left\|\sum_{i=1}^n Y_i\right\|^p\right)
    \leq C_p\sum_{i=1}^n\EE(\|Y_i\|^p),
    \]
    with $C_p:=\left(2+2^{1+1/p}\right)^p\le 24$. In particular, $C_p$ stays bounded as
    $p\to 2$. Furthermore, the proof of our interpolation result,
    Theorem~\ref{rem:ex:pairwise}$(iii)$, applied with $Y=H$, yields the sharper
    constant $C_p=2^{2-p}$.

    In the case of $\RR$, this inequality was given by Chen, Bai and Sung
    \cite{chen2014bahr}, and for separable Hilbert spaces by Pinelis
    \cite{pinelis2022multidimensional} and by Dzung and Hien \cite{DzungHien2024}.
    Pinelis \cite{pinelis2022multidimensional} gave the constant $4/(2-p)$ and asked
    whether there is a constant that does not blow up as $p$ approaches $2$
    (see also \cite{MO432247}). This was answered on MathOverflow by fedja
    \cite{fedjaMO432247}, who first showed that such a constant exists and then, using
    complex interpolation in a similar way to our proof of
    Theorem~\ref{rem:ex:pairwise}$(iii)$, obtained the constant $2^{2-p}$.  To our knowledge, these results have not appeared in print.
\end{remark}
\section{Fluctuations, learnability and metastability}
\label{subsec:learn}
 As discussed, a sequence of random variables having finite $r$-variation almost surely is stronger than almost sure convergence, with our weak type bounds providing a quantitative measure of this property. In cases where one can only conclude almost sure convergence of sequences of random variables, there is a hierarchy of quantitative ways to study their oscillations, which are all equivalent to almost sure convergence. In this section, we discuss these quantitative notions and how they relate to our main results.

 We first recall the definition of fluctuations. For a sequence $\seq{x_n}$ in $\BB$, we define \(\fluc{N}{\varepsilon}{x_n}\) to be the number of \(\varepsilon\)-fluctuations occurring in the initial segment \(\{x_1, \ldots, x_{N-1}\}\).
That is, \(\fluc{N}{\varepsilon}{x_n}\) is the largest \(k \in \NN\) such that there exist indices
\[
i_1 < j_1 \leq i_2 < j_2 \leq \cdots \leq i_k < j_k < N
\quad \text{with} \quad \|x_{i_\ell} - x_{j_\ell}\| > \varepsilon
\]
for all \(\ell = 1, \ldots, k\), and is zero if there is no such pair. Finally, we define the total number of \(\varepsilon\)-fluctuations in the sequence $\seq{x_n}$ by
\[
\flucinf{\varepsilon}{x_n} := \lim_{N \to \infty} \fluc{N}{\varepsilon}{x_n},
\]
which may be infinite. The convergence of $\seq{x_n}$ is equivalent to it having finitely many fluctuations, that is, for all $\varepsilon>0$ we have $\flucinf{\varepsilon}{x_n}<\infty$.

To motivate the hierarchy of quantitative renderings of almost sure convergence used to study the oscillations of sequences of random variables, we have the following result.
\begin{theorem}
    Let $\seq{Y_n}$ be a sequence of random variables in $\BB$. The following are equivalent:
    \begin{enumerate}
        \item[$(i)$] $\seq{Y_n}$ converges almost surely.
        \item[$(ii)$] For every $\varepsilon,\lambda \in (0,1)$ there exists $n \in \NN$ such that
        \[
        \PP\left(\exists i,j \geq n\, (\|Y_i-Y_j\|> \varepsilon)\right) \leq \lambda.
        \]
        \item[$(iii)$] For every $\varepsilon,\lambda \in (0,1)$ there exists $N \in \NN$ such that
        \[
        \PP\left(\flucinf{\varepsilon}{Y_n} \geq N\right) \leq \lambda.
        \]
        \item[$(iv)$] For every $\varepsilon,\lambda \in (0,1)$ there exists $N \in \NN$ such that, for every $a_0<b_0\leq a_1<b_1\leq \ldots$, there exists $n\leq N$ such that
        \[
        \PP\left(\exists i,j\in [a_n;b_n]\, (\|Y_i-Y_j\|\geq \varepsilon)\right)<\lambda.
        \]
        \item[$(v)$] For every $\varepsilon,\lambda \in (0,1)$ and $g:\NN\to\NN$, there exists $n \in \NN$ such that
        \[
        \PP\left(\exists i,j\in [n;n+g(n)]\, (\|Y_i-Y_j\|\geq \varepsilon)\right)<\lambda.
        \]
    \end{enumerate}
\end{theorem}
The equivalence of $(i)$--$(iii)$ follows from the continuity of the probability measure and the equivalence between convergence and having finitely many fluctuations. The equivalence of $(iv)$ and $(v)$ with the preceding statements follows from more combinatorial arguments, which we do not spell out here. We refer the interested reader to \cite[Theorem~3.2 and Sections~4.3--4.4]{neri-powell:pp:martingale}.

Statements $(ii)$--$(v)$ offer different ways of giving a quantitative account of the oscillations of a sequence of random variables that converges almost surely. The strongest of these is a quantitative rendering of statement $(ii)$, sometimes known as a \emph{rate of almost sure convergence}. 

It is well known that convergence can be arbitrarily slow in the Pointwise Ergodic Theorem, in strong laws of large numbers, and in Martingale Convergence Theorems. In particular, even in the i.i.d.\ case of the Strong Law of Large Numbers, one cannot obtain a rate in $(ii)$ that depends only on a bound on the first absolute moment. There has been recent interest, motivated by problems in statistics \cite{van2000asymptotic,waudby2024time}, in so-called \emph{distribution-uniform convergence results}; see, in particular, \cite{ruf2025concentration,waudby2024distribution} and recent extensions to the metric setting \cite{pischke2026strong}. These results show that, for the Marcinkiewicz--Zygmund Strong Law of Large Numbers for i.i.d.\ random variables, one can obtain a rate of almost sure convergence that depends on the common law only through a modulus of integrability. More precisely, it suffices to know how fast the truncated $p$th absolute moments converge to the full $p$th absolute moments, uniformly over the class of laws under consideration. Similar results were obtained by the author for the classical strong law under higher moment assumptions \cite{neri:kronecker:24,neri:quant:slln}. For related distribution-uniform rates in the pairwise independent setting of Rio's Marcinkiewicz--Zygmund strong law, see \cite{nguyen2021maximal}.

The impossibility of obtaining rates of almost sure convergence that depend only on the moments of the functions being considered motivated ergodic theorists and probabilists to consider statement $(iii)$. A quantitative rendering of statement $(iii)$ is sometimes referred to as a \emph{modulus of finite fluctuations}. More precisely, we call a function
$\phi:(0,1)\times(0,1)\to(0,\infty)$ a modulus of finite fluctuations
for $\seq{Y_{n}}$ if, for every $\lambda,\varepsilon\in(0,1)$,
\[
 \PP\left(\flucinf{\varepsilon}{Y_{n}}\geq\phi(\lambda,\varepsilon)\right)
 \leq\lambda.
\]
For fluctuation bounds for ergodic averages, see \cite{jones:1999:counting,kalikow1999fluctuations}; for martingales, see \cite{chashka:94:fluctuations,neri-powell:pp:martingale}.

Now, for $r\geq 1$, we say that a function
$\phi_{r}:(0,1)\times(0,1)\to(0,\infty)$ is a \emph{modulus of finite
$r$-variation} for $\seq{Y_{n}}$ if, for every $\lambda,\varepsilon\in(0,1)$,
\[
 \PP\left(V^{r}(\seq{Y_{n}})\geq\phi_{r}(\lambda,\varepsilon)\right)
 \leq\lambda.
\]
Given such a modulus, a modulus of finite fluctuations for $\seq{Y_{n}}$
is given by
\[
 (\lambda,\varepsilon)\mapsto
 \left(\frac{\phi_{r}(\lambda,\varepsilon)}{\varepsilon}\right)^{r}.
\]
Indeed, if $\flucinf{\varepsilon}{Y_{n}}\geq k$ for some real $k>0$,
then there are $\lceil k\rceil$ fluctuations of size greater than $\varepsilon$. Taking their distinct endpoints in increasing
order in the definition of $V^{r}$ gives
\[
 V^{r}(\seq{Y_{n}})^{r}\geq k\varepsilon^{r}.
\]
The claim follows by taking
$k=(\phi_{r}(\lambda,\varepsilon)/\varepsilon)^{r}$.

\begin{corollary}\label{cor:main:fluc}
Let $1\leq p<2$ and suppose $\BB$ is of pairwise type $q$ for some $q > p$. For every $r > p$ there is a constant $C_{r,q,p}(\BB)$ such that, if $\seq{X_n}$ are centred, pairwise i.i.d.\ $L_p(\BB)$ random variables then, for every $\varepsilon>0$ and every real $k>0$, we have
\[
 \PP\left(\flucinf{\varepsilon}{S_{n}/n^{1/p}}\geq k\right)
 \le C_{r,q,p}(\BB) \frac{\EE(\|X_{1}\|^{p})}{\varepsilon^{p}k^{p/r}},
\]
In particular a modulus of finite
fluctuations for $\{S_{n}/n^{1/p}\}$ is given by $\psi$ satisfying,
\[
 \psi(\lambda,\varepsilon)\le
 \left(\frac{C_{r,q,p}(\BB)\EE(\|X_{1}\|^{p})}
            {\lambda\varepsilon^{p}}\right)^{r/p}.
\]
\end{corollary}
\begin{proof}
The result follows from the preceding observation and Theorem~\ref{thrm:quant:main:banach}.
\end{proof}
Corollary \ref{cor:main:fluc}, in the case $p=1$ and the random variables are real-valued and independent, extends Utev’s Theorem 33 in Appendix 2 of \cite{kachurovskii:96:convergence}. The analogue of Corollary \ref{cor:main:fluc} for stationary sequences, for $p=1, r>2$, was given (in the context of ergodic averages) in \cite[Theorem 5.1]{jones:1998:oscillation} and resolved a conjecture of Ivanov stated by Kachurovskii in \cite[Conjecture 5]{kachurovskii:96:convergence}. See also  \cite[Theorem 3.2]{neri2025pointwise}, where the author extends these bounds for ergodic averages to finitely additive spaces.

For generalised truncations we have the following corresponding result.
\begin{corollary}\label{cor:rio:fluc}
Let $1<p<r\leq2$. Suppose that \eqref{H1B} and \eqref{H2B} hold as in Theorem~\ref{thm:intro-rio-banach} and that $\EE(X^{p})<\infty$. For every $\varepsilon>0$ and every real $k>0$, we have
\[
 \PP\left(\flucinf{\varepsilon}{S_{n}/n^{1/p}}\geq k\right)
 \lesssim_{p,r}\frac{C_{0}\EE(X^{p})}
 {(\varepsilon^{p}k^{p/r})\wedge(\varepsilon^{2}k^{2/r})}.
\]
In particular a modulus of finite fluctuations for $\{S_{n}/n^{1/p}\}$ is given by $\psi$ satisfying
\[
 \psi(\lambda,\varepsilon)\lesssim_{p,r}
 \frac{1}{\varepsilon^{r}}
 \max\left\{
 \left(\frac{C_{0}\EE(X^{p})}{\lambda}\right)^{r/p},
 \left(\frac{C_{0}\EE(X^{p})}{\lambda}\right)^{r/2}
 \right\}.
\] 
\end{corollary}
Statement (v) is known as the metastable formulation of almost sure convergence, with a quantitative rendering known as a \emph{rate of uniform metastable convergence}. The formulation we use is due to Avigad, Dean and Rute \cite{Avigad-Dean-Rute:Dominated:12}, who refined a notion introduced by Terence Tao \cite{tao:07:softanalysis,tao:08:ergodic} to give a quantitative version of the dominated convergence theorem. This formulation was motivated by ideas from mathematical logic. From a computational point of view, a modulus of finite fluctuations yields a rate of uniform metastable convergence, as does a rate of almost sure convergence.

A quantitative rendering of statement $(iv)$ is known as a \emph{rate of uniform learnability}. More precisely, a rate of uniform learnability is a function $\phi:(0,1)\times(0,1)\to[0,\infty)$ such that, for every $\lambda,\varepsilon\in(0,1)$ and every $a_0<b_0\leq a_1<b_1\leq\ldots$, there exists $n\leq\phi(\lambda,\varepsilon)$ such that
    \[
    \PP\left(\exists i,j\in [a_n;b_n]\, (\|Y_i-Y_j\|\geq \varepsilon)\right)<\lambda.
    \]
Motivated by similar notions in \cite{kohlenbach2014fluctuations}, the author and Powell introduced rates of uniform learnability \cite{neri-powell:pp:martingale}. These rates have been used both to improve the rates of metastability for the Pointwise Ergodic Theorem obtained in \cite{AVIGAD-GERHARDY-TOWSNER:10:Ergodic} and to give the first quantitative version of the celebrated Robbins--Siegmund theorem \cite{NeriPowell:RS:2024}.

If we allow $\phi$ to depend also on $a_0<b_0\leq a_1<b_1\leq\ldots$, we call it a \emph{dependent rate of uniform learnability}. In \cite[Theorem~1]{NeriPischkePowelllearn} it is shown that dependent learnable rates are computationally equivalent to rates of uniform metastable convergence. A learnable rate of uniform convergence therefore yields a rate of uniform metastable convergence (cf.\ \cite[Lemma~3.5]{neri-powell:pp:martingale}). Furthermore, a learnable rate of uniform convergence can itself be obtained from a modulus of finite fluctuations. More precisely, suppose that $\phi$ is a modulus of finite fluctuations for $\seq{Y_{n}}$. Then, (see \cite[Proposition~5.1]{neri:unpub:2026:oscillations} or \cite[Proposition 2.10]{neri2025pointwise}), a learnable rate of uniform convergence for $\seq{Y_{n}}$ is given by
\[
 \psi(\lambda,\varepsilon)
 :=\frac{2}{\lambda}
   \phi\left(\frac{\lambda}{2},\frac{\varepsilon}{2}\right).
\]
 Thus, even when a modulus of finite fluctuations is not known, constructing a learnable rate directly gives a strengthening of uniform metastability. In particular, substituting the modulus from Corollary~\ref{cor:main:fluc}, we see that $\{S_{n}/n^{1/p}\}$ has a learnable rate of uniform convergence given by
\[
 \psi(\lambda,\varepsilon)
 :=\frac{2}{\lambda}
   \left(\frac{2^{p+1}C_{r,q,p}(\BB)\EE(\|X_{1}\|^{p})}
              {\lambda\varepsilon^{p}}\right)^{r/p}
=
 \frac{2\bigl(2^{p+1}C_{r,q,p}(\BB)\EE(\|X_{1}\|^{p})\bigr)^{r/p}}
      {\lambda^{1+r/p}\varepsilon^{r}}
\]
Similarly, substituting the modulus from Corollary~\ref{cor:rio:fluc} gives the learnable rate
\[
 \psi(\lambda,\varepsilon)
 :=\frac{2^{r+1}}{\lambda\varepsilon^{r}}
 \max\left\{
 \left(\frac{2C_{p,r}C_{0}\EE(X^{p})}{\lambda}\right)^{r/p},
 \left(\frac{2C_{p,r}C_{0}\EE(X^{p})}{\lambda}\right)^{r/2}
 \right\}
\]
for some $C_{p,r}$. In fact, in both cases we obtain a better learnable rate if we use the fluctuation bound directly.
\begin{corollary}
\label{cor:main:learn}
Under the assumptions of Corollary~\ref{cor:main:fluc}, $\{S_n/n^{1/p}\}$ has a learnable rate of uniform convergence $\psi$ satisfying
\[
 \psi(\lambda,\varepsilon)
  \le \frac{C_{q,r,p}(\BB)\bigl(\EE(\|X_{1}\|^{p})\bigr)^{r/p}}
      {\lambda^{r/p}\varepsilon^{r}}.
\]
\end{corollary}
\begin{proof}
Fix $\lambda,\varepsilon\in(0,1)$ and
$a_{0}<b_{0}\leq a_{1}<b_{1}\leq\cdots$, set $B_{n}:=S_{n}/n^{1/p}$,
and let
\[
 D_{m}:=\left\{\exists i,j\in[a_{m};b_{m}]\,
                    (\|B_{i}-B_{j}\|\geq\varepsilon)\right\}.
\]
Since each interval on which $D_{m}$ occurs contributes an
$\varepsilon/2$-fluctuation, the number of such intervals among the
first $N$ is at most $\min\{N,\flucinf{\varepsilon/2}{B_{n}}\}$.
Taking expectations and applying Corollary~\ref{cor:main:fluc} gives
\begin{align*}
 \frac{1}{N}\sum_{m=0}^{N-1}\PP(D_{m})
 &\leq \frac{1}{N}\sum_{k=1}^{N}
       \PP\left(\flucinf{\varepsilon/2}{B_{n}}\geq k\right)\\
 &\le\frac{2^{p}C_{q,r,p}(\BB)\EE(\|X_{1}\|^{p})}{N\varepsilon^{p}}
       \sum_{k=1}^{N}k^{-p/r}\\
 &\leq \frac{2^{p}rC_{q,r,p}(\BB)}{r-p}
       \frac{\EE(\|X_{1}\|^{p})}{\varepsilon^{p}N^{p/r}},
\end{align*}
where the last inequality follows by comparison with
$\int_{0}^{N}x^{-p/r}\,dx$, since $p<r$. Thus, setting
\[
 \psi(\lambda,\varepsilon)
 :=\left(
     \frac{2^{p}C_{q,r,p}(\BB)r}{r-p}
     \frac{\EE(\|X_{1}\|^{p})}{\lambda\varepsilon^{p}}
   \right)^{r/p} 
\]
and taking $N=\lfloor\psi(\lambda,\varepsilon)\rfloor+1$, we obtain
some $m<N$ with $\PP(D_{m})<\lambda$. Since
$m\leq\psi(\lambda,\varepsilon)$, this gives the claimed learnable
rate of uniform convergence.
\end{proof}

\begin{corollary}\label{cor:rio:learn}
Under the assumptions of Corollary~\ref{cor:rio:fluc}, $\{S_{n}/n^{1/p}\}$ has a learnable rate of uniform convergence $\psi$ satisfying
\[
 \psi(\lambda,\varepsilon)
 \lesssim_{p,r}
 \frac{\bigl(C_{0}\EE(X^{p})\bigr)^{r/p}\vee
       \bigl(C_{0}\EE(X^{p})\bigr)^{r/2}}
      {\lambda^{r/p}\varepsilon^{r}}.
\]
\end{corollary}
\begin{proof}
The result follows from the exact same argument as in Corollary~\ref{cor:main:learn}, using Corollary \ref{cor:rio:fluc} in place of Corollary \ref{cor:main:fluc}.
\end{proof}

In \cite{neri:2026:oscillations} we introduced so-called $R$-learnable rates, for $R\geq1$. More precisely, an $R$-learnable rate of uniform convergence is a function $\phi_R:(0,1)\times(0,1)\to[0,\infty)$ such that, for every $\lambda,\varepsilon\in(0,1)$ and every $a_0<b_0\leq a_1<b_1\leq\ldots$ with $a_0\geq1$ and $b_m/a_m>R$ for all $m$, there exists $n\leq\phi_R(\lambda,\varepsilon)$ such that
    \[
    \PP\left(\exists i,j\in [a_n;b_n]\, (\|Y_i-Y_j\|\geq \varepsilon)\right)<\lambda.
    \]
For $R>1$, such a rate is only required to be uniform over intervals satisfying the lacunarity condition $b_m/a_m>R$. A $1$-learnable rate of uniform convergence is a learnable rate of uniform convergence, since $b_m>a_m$. In \cite[Theorem~1.5]{neri:unpub:2026:oscillations}, using ideas from mathematical logic\footnote{This work as well as the present article grew out of the efforts of the  author and collaborators to extend Kohlenbach's proof mining programme \cite{kohlenbach:08:book} to probability theory \cite{neri2026systematic,NeriPischke2023}. The programme uses tools from mathematical logic to extract quantitative information from proofs. Recent applications include quantitative results on generalised P\'olya urns \cite{neri2026quantitative},  bounds on self-avoiding walks \cite{arikok2026quantitative} and rates for generalised stochastic Fej\'er monotonicity problems \cite{ NeriPischkePowell:fejer:rates,NeriPischkePowell2026, PischkePowell2026}.} we obtained the following $R$-learnable rate for Etemadi's Strong Law of Large Numbers for pairwise i.i.d.\ random variables \cite{etemadi1981elementary}.
\begin{theorem}\label{thrm:old:main2}
Let \(\seq{X_n}\) be a sequence of centred, pairwise i.i.d.\ real-valued random variables with  $\mu:=\EE(|X_n|)<\infty$. Then, for $R>1$,  $\seq{S_n/n}$ has an $R$-learnable rate of uniform convergence $E_R(\lambda,\varepsilon)$ satisfying
\[
E_R(\lambda,\varepsilon) \lesssim \frac{\rho^4}{\varepsilon^5 \lambda^2}
\]
where $\rho:=\max\left\{1,1/(3(R-1)),\mu/2\right\}$.
\end{theorem}
Taking $p=1$ and any fixed $1<r<2$, Corollary~\ref{cor:main:learn} not only improves Theorem~\ref{thrm:old:main2} from an $R$-learnable rate for $R>1$ to one for $R=1$, but also improves the dependence on $\varepsilon$ and $\lambda$ from $\varepsilon^{-5}\lambda^{-2}$ to $\varepsilon^{-r}\lambda^{-r}$. For $r=2$, the dependence on $\varepsilon$ still improves, while the power of $\lambda$ remains the same.

\noindent{\bf Acknowledgements.} The author interacted with large language models (LLMs) while working on this paper.

The initial aim of this project was to improve the learnable rates in the main result of the author's earlier paper \cite{neri:2026:oscillations} (which was written without the use of LLMs) by removing the lacunarity condition, and to generalise those results to the Marcinkiewicz--Zygmund Strong Law of Large Numbers.

\begin{itemize}
    \item The author first worked with Anthropic's Claude Opus 5.5. Although the author was unable to remove the lacunarity condition while working with this model, Claude helped translate Rio's arguments in \cite{rio:1995:vitesses} from French into English and fill in some of the details omitted there. The author later came across the papers \cite{anh2021marcinkiewicz,thanh2020baum}, which extend Rio's result to varying normalising constants and give the arguments in detail. For some steps, these arguments are simpler than those produced by Claude. Through these interactions with Claude, the author was able to generalise the main result of \cite{neri:2026:oscillations} to Rio's Marcinkiewicz--Zygmund Strong Law of Large Numbers with generalised truncations, although the lacunarity condition remained.

    \item The author then began working with OpenAI's GPT-5.6 Sol. Through this interaction, the author was able to remove the lacunarity condition from both the main result of \cite{neri:2026:oscillations} and its initial extension to Rio's Marcinkiewicz--Zygmund Strong Law of Large Numbers.

    \item The author then used GPT-5.6 Sol to understand the arguments in the proofs of \cite[Theorem~B]{jones:1998:oscillation} and \cite[Theorem~33]{kachurovskii:96:convergence}. Through this interaction, the author developed the proof of Theorem~\ref{thm:main} for $p>1$.

    \item The author then gave GPT-5.6 Sol the construction for $p>1$ and asked for a proof in the case $p=1$. The model provided a rather involved argument. The proof of Theorem~\ref{thm:main} for $p=1$ presented here was obtained without further interaction with the model on this problem, although the idea of considering the set $\mathcal{G}_\tau$ appeared in the model's proposed solution.

    \item Working with GPT-5.6 Sol, the author then went carefully through the proof of Theorem~\ref{thm:main} and, after extended discussions, was able to obtain Theorem~\ref{thm:intro-rio-banach} for real-valued random variables.

    \item Once Theorems~\ref{thm:main} and~\ref{thm:intro-rio-banach} had been proved for real-valued random variables, it became clear that all the arguments lift directly to Banach spaces, provided that one has, for Theorem~\ref{thm:main}, the von Bahr--Esseen inequality for pairwise independent random variables and, for Theorem~\ref{thm:intro-rio-banach}, a suitable generalisation of Rio's assumptions. This prompted the author to introduce the notion of pairwise type, the main theoretical contribution of this paper.

    \item The author then started working with OpenAI's GPT-6.2 Astra to develop the theory of pairwise type presented in this paper. The following results were obtained after lengthy discussions with the model:
    \begin{itemize}
        \item The proof of the implication $(iii)\implies(i)$ in Theorem~\ref{thrm:gen:deacosta}.
        \item Example~\ref{ex:than:false}.
        \item Step~3 of the proof of the implication $(iii)\implies(iv)$ in Theorem~\ref{thrm:main:banach}. The first two steps were obtained by the author after using the model to understand de Acosta's arguments in \cite{deacosta:1981:inequalities}.
    \end{itemize}
    Items $(ii)$--$(iv)$ of Theorem~\ref{rem:ex:pairwise} were produced by the model, either after minimal discussion with the author or directly on request.
\end{itemize}
LLMs were also used to proofread the manuscript, to suggest wording for some expository passages, mainly in the introduction, and to find several relevant results in the literature.

The author carefully checked and rewrote all proofs and examples generated by LLMs.

\bibliographystyle{plain}
\bibliography{ref}
\end{document}